\documentclass[11pt,a4paper]{article}
\usepackage[margin=26mm]{geometry}
\usepackage[T1]{fontenc}
\usepackage{lmodern}
\usepackage{amsmath,amsthm,amssymb,mathtools,amscd}
\usepackage{graphicx}
\usepackage{algorithm,algorithmic}
\usepackage{subfigure,multirow}
\usepackage[hidelinks]{hyperref}
\hypersetup{
  pdftitle={A Dual-Space Langevin Sampling Framework for Linear Inverse Problems with Nonsmooth Regularization},
  pdfauthor={Chaofeng Dong, Qinian Jin, Wei Wang, Yuxin Xia}
}

\numberwithin{equation}{section}
\numberwithin{algorithm}{section}
\newtheorem{theorem}{Theorem}[section]
\newtheorem{lemma}[theorem]{Lemma}
\newtheorem{proposition}[theorem]{Proposition}
\newtheorem{corollary}[theorem]{Corollary}
\newtheorem{assumption}[theorem]{Assumption}
\newtheorem{Rule}[theorem]{Rule}
\theoremstyle{definition}
\newtheorem{example}[theorem]{Example}
\theoremstyle{remark}
\newtheorem{remark}[theorem]{Remark}

\newcommand{\R}{\mathcal{R}}
\newcommand{\A}{\mathbf{A}}
\DeclareMathOperator{\Law}{Law}
\newcommand{\email}[1]{\mbox{\href{mailto:#1}{\nolinkurl{#1}}}}
\date{\vspace{-1em}}

\title{\bfseries\fontsize{15}{18}\selectfont
A Dual-Space Langevin Sampling Framework for\\
Linear Inverse Problems with Nonsmooth Regularization%
\thanks{\textbf{Funding.} The work of Y. Xia is supported by the National Natural Science Foundation of China (No.~12401556) and the Natural Science Foundation of Heilongjiang Province, China (No. QC2026A002). The work of C. Dong is supported by Scientific Research Fund of Zhejiang Provincial Education Department (No.~Y202557873).}}

\author{Chaofeng Dong%
\thanks{\raggedright College of Data Science, Jiaxing University, Jiaxing 314001, Zhejiang Province, PR China (\email{dongchaofeng@zjxu.edu.cn}).}
\and Qinian Jin%
\thanks{\raggedright Mathematical Sciences Institute, Australian National University, Canberra, ACT 2601, Australia (\email{qinian.jin@anu.edu.au}).}
\and Wei Wang%
\thanks{\raggedright Corresponding author. College of Data Science, Jiaxing University, Jiaxing 314001, Zhejiang Province, PR China; Provincial Key Laboratory of Multimodal Perceiving and Intelligent Systems, Jiaxing University, Jiaxing 314001, Zhejiang Province, PR China (\email{weiwang@zjxu.edu.cn}). ORCID: \href{https://orcid.org/0000-0002-3316-8438}{0000-0002-3316-8438}.}
\and Yuxin Xia%
\thanks{\raggedright School of Mathematics, Harbin Institute of Technology, Harbin 150001, Heilongjiang Province, PR China (\email{yuxinxia@hit.edu.cn}).}}

\begin{document}
\maketitle
\begin{abstract}
We develop a dual-space Langevin sampling method for linear
inverse problems with strongly convex, possibly nonsmooth regularizers.
We exploit the differentiability of the convex conjugate to construct
a dual posterior of Gibbs form relative to a Gaussian reference measure without
smoothing the regularizer.
A recovery map derived from convex duality induces the corresponding
primal distribution. We prove that both measures are well
defined and locally Lipschitz in the data with respect to the Hellinger
distance. For finite-dimensional data, we introduce the Dual Unadjusted
Langevin Algorithm (DULA), which generates a Markov chain in the
data space. The recovery map sends
the dual posterior mode to the unique Tikhonov minimizer.
We derive second-moment bounds and nonasymptotic Wasserstein sampling
error estimates for the dual and primal iterates.
For fixed data dimension, under a source condition and suitable
choices of parameters and burn-in, the laws of the primal iterates converge to the
point mass at the regularizer-minimizing solution at rate
$O(\sqrt{\delta})$ in $2$-Wasserstein distance as the noise bound
$\delta\to0$. The sample averages have mean-square error $O(\delta)$.
Numerical experiments in seismic travel-time tomography and computed
tomography illustrate the effectiveness of DULA in recovering sparse
and piecewise constant structures.

\medskip
\noindent\textbf{Keywords.} linear inverse problems, nonsmooth regularization, convex duality,
Langevin sampling, Markov chain Monte Carlo, small-noise consistency

\smallskip
\noindent\textbf{MSC 2020.} 65J22, 65C05, 65C40
\end{abstract}

\section{Introduction}
Consider the linear ill-posed problem
\begin{equation}\label{1.1}
Ax = y,
\end{equation}
where $A: X \to Y$ is a bounded linear operator from a Banach space $X$ to a Hilbert space $Y$. By taking into account \textit{a priori} information about the sought solution,
we may use a proper, lower semi-continuous, convex function $\R: X \to (-\infty, \infty]$ to select
a solution $x^\dag$ of $A x = y$ such that
\begin{align}\label{R_min}
\R(x^\dag) = \min\{\R(x): x \in X \mbox{ and } A x = y\},
\end{align}
which, if it exists, is called a $\R$-minimizing solution of \eqref{1.1}. The data $y$ are usually not known exactly; instead only noisy measurements $\tilde y$ with $\|y - \tilde y\| \le \delta$ are available. Due to the ill-posedness, standard inversion techniques require regularization.  A standard approach is variational regularization, which balances a data-fitting term with the penalty $\mathcal R$.  Tikhonov-type regularization minimizes
\[
\Phi_{\alpha}(x) := \frac{1}{2}\|Ax - \tilde y\|^2 + \alpha \mathcal{R}(x),
\]
where $\mathcal{R}(x)$ is a convex penalty. Convergence results have been established in \cite{ChengHofmannLu2014, skhk12}. For an additive Gaussian white-noise observation model, the
Cameron--Martin formula motivates the data-fitting functional
\begin{align}
   \mathcal{S}(g; \tilde y):=\frac{1}{2}\|g\|_Y^2-\langle \tilde y,g\rangle,\quad g\in Y.
\end{align}
When $\tilde y\in Y$, this functional differs from
$\frac12\|g-\tilde y\|_Y^2$ only by a term independent of $g$.
In infinite dimensions, the white-noise contribution
to $\langle\tilde y,g\rangle$ is understood as a Gaussian
process indexed by $g\in Y$. Hereafter, we restrict our
analysis to $Y$-valued observations.

Unlike deterministic methods, Bayesian inference places the inverse problem in a statistical framework, treating the unknown solution, the observational noise as random variables.
Combining the forward model, prior information about the solution, and the noise distribution, one obtains the posterior distribution of the solution given the data.
By providing point estimates together with uncertainty information,
such as credible intervals, Bayesian inversion has attracted
considerable attention
\cite{KaipioSommersalo2005,Bardsley2012,S10}.
A substantial theory of infinite-dimensional Bayesian inversion
has been developed; see \cite{S10} and the recent review
\cite{JiaMengZhang2025}.
Applications include diffusive optical tomography
\cite{NewtonLiStuart2020}, passive inverse scattering
\cite{YinYan2024}, and many other inverse problems.

In the Bayesian setting, prior modeling is closely related
to variational regularization.
Under appropriate MAP formulations, the prior contributes
a regularization term to the associated optimization problem.
For a conventional Bayesian model on $X$ with prior $\mu_0$
and likelihood potential $\Phi_{\rm pr}$, the posterior $\mu^y$
has Radon--Nikodym derivative
\[
\frac{d\mu^y}{d\mu_0}(x)
=\frac{1}{Z_{\rm pr}(y)}\exp\bigl(-\Phi_{\rm pr}(x;y)\bigr),
\]
where $Z_{\rm pr}(y)$ is the normalizing constant \cite{S10}.
The prior measure encodes information about the regularity
and spatial structure of the unknown.

Nonsmooth penalties, such as TV or the $\ell_1$ norm, are useful to promote edges or
sparsity in reconstruction.
Their incorporation into probability models, however,
requires care.
For example, certain discrete TV priors lack discretization
invariance, and their conditional mean estimates may lose
edge-preserving features as the discretization is refined
\cite{LassasSiltanen2004}.
Variable-index Besov priors \cite{JiaPengGao2016} and
TV--Gaussian priors \cite{YaoHuLi2016} provide different
approaches to non-Gaussian modeling in function spaces.
The latter incorporate a TV penalty by reweighting a
Gaussian reference measure.

While these constructions address prior modeling,
nonsmooth potentials also pose challenges for gradient-based sampling. For TV--Gaussian priors, Yao et al.\ developed a splitting
pCN scheme to improve sampling efficiency \cite{YaoHuLi2016}.
More generally,  Proximal MCMC methods exploit
Moreau--Yosida approximations and proximal mappings  to address nonsmoothness
\cite{Pereyra2016,DurmusMoulinesPereyra2022}.
These developments motivate us to explore a dual-space
construction in which the differentiability of the convex
conjugate enables Langevin sampling without smoothing the dual potential.

Consider the Lagrangian $L(x,\lambda) := \R(x) - \langle \lambda, Ax - y\rangle$. The dual function is
\[
\inf_{x\in X} L(x,\lambda) = -\R^*(A^*\lambda) + \langle\lambda, y \rangle,
\]
where $A^*: Y \to X^*$ is the adjoint of $A$ and $\R^*$ is the Legendre--Fenchel conjugate of $\R$.
The dual problem reads
\begin{align}\label{DP0}
\min_{\lambda\in Y} \left\{ d_y(\lambda) := \R^*(A^*\lambda) - \langle \lambda, y\rangle \right\}.
\end{align}
Like the data-fitting functional $\mathcal S$ introduced above,
$d_y$ consists of a data-independent convex term and a linear
coupling with the observations.
Here these terms are $\mathcal R^*(A^*\lambda)$ and
$-\langle\lambda,y\rangle$, respectively, and the objective
arises from convex duality.
If $\R$ is strongly convex,  then $\R^*$ is continuously differentiable and its gradient $\nabla\R^*$ is Lipschitz. Consequently, $d_y$ is continuously differentiable even
when $\mathcal R$ is nonsmooth. Related dual gradient flows and stochastic asymptotical regularization were studied in \cite{Jin2022, JinWang2023, ZhangChen2024, WangXia2026}.

We use this dual objective to define the potential
\begin{equation*}
  \Phi(\lambda;y) := \frac{\R^{*}(A^*\lambda) - \langle \lambda, y\rangle}{\sigma},
\end{equation*}
where $\sigma>0$ is a predetermined constant.  Note that if $\lambda^*$ is a minimizer of $\lambda \to \Phi(\lambda; y)$ over $Y$, then $A \nabla \R^*(A^*\lambda^*) = y$ which means that $x^* := \nabla \R^*(A^*\lambda^*)$ satisfies $A x^* = y$ and, by the subdifferential calculus, $A^* \lambda^* \in \partial \R(x^*)$. Thus, for any $x \in X$ satisfying $A x = y$, we have
\begin{align*}
\R(x) - \R(x^*) \ge \langle A^*\lambda^*, x-x^*\rangle = \langle \lambda^*, A x - A x^* \rangle = 0,
\end{align*}
which demonstrates that $x^*$ is the minimizer of \eqref{R_min}. This motivates the recovery map $T:Y\to X$ given by
$$
T(\lambda) := \nabla \R^*(A^*\lambda), \quad \forall \lambda \in Y
$$
The recovery map $T$ allows us to construct a probability
measure on $X$ by first specifying one on $Y$. We use the dual
potential $\Phi(\cdot;y)$ to define the \emph{dual posterior} $\mu^y$
on $Y$ via the Radon--Nikodym derivative
\begin{equation*}
  \frac{d\mu^y}{d\mu_0}(\lambda) = \frac{1}{Z(y)} \exp\bigl(-\Phi(\lambda;y)\bigr).
\end{equation*}
Here $\mu_0$ is a Gaussian reference measure on $Y$ and $Z(y)$ is the normalizing constant.
The corresponding induced primal distribution
is defined by
\[
\nu^y:=T_\#\mu^y.
\]
We will show that the dual posterior $\mu^y$ is well-defined and depends
locally Lipschitz continuously on the data in the Hellinger
metric and that the induced primal distribution $\nu^y$ inherits
this stability.
Samples $\lambda\sim\mu^y$ can therefore be mapped to
samples $x=T(\lambda)\sim\nu^y$.
The distribution $\nu^y$ is determined by the dual potential,
the Gaussian reference measure and $T$. We do not assume that
$\nu^y$ coincides with the conventional posterior.
For finite-dimensional data, the Gaussian reference measure
contributes a quadratic term to the negative log-density,
yielding a strongly convex potential with a Lipschitz gradient.
Discretizing the associated Langevin dynamics gives the Dual
Unadjusted Langevin Algorithm (DULA), for which we establish
moment bounds and non-asymptotic sampling error estimates
for the dual and primal iterates.
 For a finite-dimensional observation space $\mathbb R^d$,
DULA evolves the Langevin chain in the data space, even when the
unknown belongs to an infinite-dimensional space $X$.
For fixed $d$, the sampling dimension therefore does not grow
as the primal discretization is refined.
This structure is particularly attractive when $d\ll n$, where
$n$ is the dimension of the discretized unknown, and offers a
potential computational advantage over primal-space sampling.

We further connect the dual parameters to variational
regularization and prove small-noise consistency of the
primal iterates and their sample averages under suitable
assumptions.
More precisely, for fixed data dimension and under the
source condition and parameter choices of
Theorem~\ref{thm:primal-consistency}, a burn-in length of order
$\delta^{-1}\log(1/\delta)$ with a sufficiently large prefactor
ensures an $O(\sqrt\delta)$ convergence rate in the
$2$-Wasserstein distance from the primal iterate distributions
to the Dirac measure at the $\mathcal R$-minimizing solution,
as the noise level $\delta\to0$.
The corresponding sample averages have mean-square reconstruction
error $O(\delta)$, uniformly in the number of retained samples;
see Corollary~\ref{cor:primal-rates}.  Numerical experiments in seismic travel-time tomography
and CT image reconstruction illustrate the method and compare
its reconstruction performance with MYULA.

The paper is organized as follows.
Section~\ref{sec:pre} recalls the necessary background in
convex analysis and Bayesian inversion.
Section~\ref{sec:dualpost} establishes the well-posedness
of the dual posterior and its induced primal distribution.
Section~\ref{sec:DULA} develops DULA and its convergence
theory, including its connection with regularization,
small-noise consistency, and convergence rates.
Section~\ref{sec:num} presents the numerical experiments.

\section{Preliminaries}\label{sec:pre}

Throughout the paper we work under the following assumptions.

\begin{assumption}\label{dgm.ass1}
~
\begin{enumerate}
\item[\emph{(i)}] $X$ is a reflexive Banach space and $Y$ is a separable Hilbert space.

\item[\emph{(ii)}] $\R : X\to (-\infty, \infty]$ is proper, lower semi-continuous, and strongly convex in the sense that there is a constant $c_0 >0$ such that
\begin{align*}
\R(t x_1 + (1-t) x_0) + c_0 t(1-t) \|x_1 - x_0\|^2 \le t \R(x_1) + (1-t) \R(x_0)
\end{align*}
for all $x_0, x_1 \in {\rm dom}(\R)$ and $0\le t\le 1$, where ${\rm dom}(\R) := \{x \in X: \R(x) < \infty\}$ is nonempty by the properness of $\R$.

\item[\emph{(iii)}]$A:X\to Y$ is a bounded linear operator.
The adjoint operator $A^*:Y\rightarrow X^*$ is defined by the duality relation
\[
\langle Ax,\lambda\rangle_Y
=
\langle x,A^*\lambda\rangle_{X,X^*},
\qquad
x\in X,\ \lambda\in Y,
\]
where $X^*$ denotes the dual space of $X$.
\end{enumerate}
\end{assumption}

Recall that, for a proper, lower semi-continuous, convex function $\R: X \to (-\infty,\infty]$, its subdifferential at a point $x \in {\rm dom}(\R)$ is defined by
\[
\partial\R(x) := \{\xi \in X^* : \R(x') \ge \R(x) + \langle\xi, x'-x\rangle,\ \forall x'\in X\}.
\]
 The Legendre--Fenchel conjugate $\R^*: X^* \to (-\infty,\infty]$ of $\R$ is given by
\[
\R^*(\xi) := \sup_{x\in X} \{\langle\xi,x\rangle - \R(x)\}, \quad \forall \xi \in X^*.
\]
There holds the Fenchel--Young identity
\[
\xi \in \partial\R(x) \iff x \in \partial\R^*(\xi) \iff \R(x) + \R^*(\xi) = \langle\xi,x\rangle.
\]
Moreover, we have the following result on the differentiability of $\R^*$, see \cite[Corollary 3.5.11]{ZA02}.

\begin{proposition}\label{dgm.prop1}
Under Assumption~\ref{dgm.ass1} {\rm (i)-(ii)}, $\mathrm{dom}(\R^*) = X^*$, $\R^*: X^* \to {\mathbb R}$ is Fr\'echet differentiable everywhere, and its gradient $\nabla \R^*$ maps $X^*$ into $X$ with the Lipschitz property
\begin{equation}\label{eq:prop2_2}
\|\nabla \R^*(\xi') - \nabla \R^*(\xi) \| \le \frac{\|\xi'-\xi\|}{2c_0}
\end{equation}
for all $\xi', \xi \in X^*$.
\end{proposition}

We now recall the required notions from probability on Hilbert spaces. A Gaussian measure $\mu_0$ on $Y$ is denoted by $\mathcal{N}(0,\Sigma)$, where $\Sigma: Y\to Y$ is a positive, self-adjoint, trace-class operator. The Hellinger distance between two probability measures $\mu$ and $\nu$ (both absolutely continuous with respect to some measure $\zeta$) is
\[
d_{\mathrm{Hell}}(\mu,\nu) = \left( \int \Bigl( \sqrt{d\mu/d\zeta} - \sqrt{d\nu/d\zeta} \Bigr)^2 d\zeta \right)^{1/2}.
\]

The following conditions on $\Phi$ will be used in Section~\ref{sec:dualpost} (cf.~\cite[Assumption~2.6]{S10}).
\begin{assumption}\label{Ass1}
The potential function $\Phi: Y \times Y \to \mathbb{R}$ satisfies:
\begin{enumerate}
\item[{\rm (i)}] (Lower bound) For every $\epsilon>0$ and $r>0$ there exists $M = M(\epsilon,r)\in \mathbb{R}$ such that $\Phi(\lambda;y) \ge M - \epsilon \|\lambda\|_Y^2$ for all $\lambda\in Y$ and $\|y\|_Y<r$.

\item[{\rm (ii)}] (Local upper bound) For every $r>0$ there exists $K=K(r)>0$ such that $\Phi(\lambda;y) \le K$ when $\max\{\|\lambda\|_Y,\|y\|_Y\}<r$.

\item[{\rm (iii)}] (Local Lipschitz in $\lambda$) For every $r>0$ there exists $L(r)>0$ such that $|\Phi(\lambda_1;y)-\Phi(\lambda_2;y)| \le L\|\lambda_1-\lambda_2\|_Y$ for all $\max\{\|\lambda_1\|,\|\lambda_2\|,\|y\|\}<r$.

\item[{\rm (iv)}] (Lipschitz in $y$) For every $\epsilon>0$ there exists $C=C(\epsilon)\in\mathbb{R}$ such that $|\Phi(\lambda;y_1)-\Phi(\lambda;y_2)| \le \exp(\epsilon\|\lambda\|_Y^2 + C)\,\|y_1-y_2\|_Y$ for all $y_1,y_2\in Y$ and $\lambda\in Y$.
\end{enumerate}
\end{assumption}

\section{Dual posterior measure and its well-posedness}\label{sec:dualpost}
\subsection{Construction and stability of the dual posterior}\label{sec:dual-well}

Under Assumption~\ref{dgm.ass1}, we study the dual posterior
on the data space $Y$, which may be infinite-dimensional.
For $y\in Y$, recall the dual potential
\begin{equation}\label{def:Phi}
\Phi(\lambda;y)
= \frac{\R^{*}(A^*\lambda)
-\langle \lambda, y\rangle}{\sigma},
\qquad \lambda\in Y,
\end{equation}
where $\sigma>0$ is fixed.

Let $\mu_0=\mathcal N(0,\Sigma)$ be a Gaussian reference probability measure on $Y$, where $\Sigma:Y\to Y$ is a positive, self-adjoint, trace-class covariance operator. We define the dual posterior $\mu^y$ by
\begin{equation}\label{eq:dualpost}
\frac{d\mu^y}{d\mu_0}(\lambda)
= \frac{1}{Z(y)}\exp\left(-\Phi(\lambda;y)\right),
\end{equation}
where
$$
Z(y)=\int_Y \exp\!\bigl(-\Phi(\lambda;y)\bigr)\,d\mu_0(\lambda)
$$
is the normalization constant.

{
\begin{theorem}[Well-posedness of the dual posterior]\label{th:dual-wellposed}
Under Assumption~\ref{dgm.ass1}, $0<Z(y)<\infty$ for every $y\in Y$,
and \eqref{eq:dualpost} defines a probability measure $\mu^y$ on $Y$.
Moreover, for every $r>0$ there exists $C(r)>0$ such that
\begin{equation}\label{eq:dual-lip}
 d_{\mathrm{Hell}}(\mu^y,\mu^{y'})\le C(r)\|y-y'\|_Y
\end{equation}
whenever $\|y\|_Y,\|y'\|_Y<r$.
\end{theorem}
}

\begin{proof}
{We verify Assumption~\ref{Ass1} directly for the potential
\eqref{def:Phi}. Fix $r>0$ and write $B_r=\{v\in Y:\|v\|_Y\le r\}$.

\emph{(i) Lower bound.}
Choose $x_0\in\operatorname{dom}\mathcal R$. The definition of the conjugate
gives $\sigma\Phi(\lambda;y)\ge\langle\lambda,Ax_0-y\rangle-\mathcal R(x_0)$.
Thus, for $y\in B_r$ and any $\epsilon>0$, Young's inequality yields
\[
 \Phi(\lambda;y)\ge -\epsilon\|\lambda\|_Y^2
 -\frac{(\|Ax_0\|_Y+r)^2}{4\epsilon\sigma^2}
 -\frac{\mathcal R(x_0)}{\sigma}.
\]

\emph{(ii)--(iii) Local upper bound and Lipschitz continuity in $\lambda$.}
By the chain rule, $\sigma\nabla_\lambda\Phi(\lambda;y)
=A\nabla\mathcal R^*(A^*\lambda)-y$. For $\lambda,y\in B_r$,
Proposition~\ref{dgm.prop1} therefore gives
\[
 \|\nabla_\lambda\Phi(\lambda;y)\|_Y
 \le \frac{1}{\sigma}\left(\|A\nabla\mathcal R^*(0)\|_Y
       +\frac{\|A\|^2r}{2c_0}+r\right)=:L_r .
\]
Integrating along the segment between $\lambda_1,\lambda_2\in B_r$
gives $|\Phi(\lambda_1;y)-\Phi(\lambda_2;y)|
\le L_r\|\lambda_1-\lambda_2\|_Y$, proving (iii).
Taking $\lambda_2=0$ gives the upper bound
$\Phi(\lambda_1;y)\le |\mathcal R^*(0)|/\sigma+rL_r$ required in (ii).

\emph{(iv) Dependence on the data.}
The linear data term gives, for all $\lambda,y,y'\in Y$,
\[
 |\Phi(\lambda;y)-\Phi(\lambda;y')|
 \le \sigma^{-1}\|\lambda\|_Y\,\|y-y'\|_Y .
\]
For each $\epsilon>0$, the function $t\mapsto t e^{-\epsilon t^2}$
is bounded on $[0,\infty)$, so the coefficient on the right is at most
$\exp(\epsilon\|\lambda\|_Y^2+C_{\epsilon,\sigma})$. This proves (iv).

Since $\mu_0$ is a Gaussian probability measure on $Y$, conditions (i)--(iii)
imply $0<Z(y)<\infty$ for every $y\in Y$ by \cite[Theorem~4.1]{S10}.
With $\mu^y$ thus defined by \eqref{eq:dualpost}, conditions (i), (ii), and (iv)
yield the Hellinger estimate \eqref{eq:dual-lip} by \cite[Theorem~4.2]{S10}.}
\end{proof}

\subsection{Induced primal posterior and inherited stability}\label{sec:primal}

We now show how the recovery map induces a distribution
on $X$ that inherits the Hellinger stability of the dual posterior.

The primal and dual variables are related through the Fenchel optimality
condition
\[
A^*\lambda\in\partial\mathcal R(x)
\quad\Longleftrightarrow\quad
x\in\partial\mathcal R^*(A^*\lambda).
\]
Since $\mathcal R^*$ is Fr\'echet differentiable by
Proposition~\ref{dgm.prop1}, this relation reduces to
\[
x=\nabla\mathcal R^*(A^*\lambda).
\]
This motivates the map $T:Y\to X$ defined by
\begin{equation}\label{eq:mapT}
T(\lambda):=\nabla\mathcal R^*(A^*\lambda).
\end{equation}
By Proposition~\ref{dgm.prop1}, we have
\begin{equation}\label{eq:T-Lipschitz}
\|T(\lambda_1)-T(\lambda_2)\|_X
\le
C_T\|\lambda_1-\lambda_2\|_Y,
 \qquad C_T:=\frac{{\|A\|}}{2c_0},
\end{equation}
which implies that $T$ is globally Lipschitz continuous and, in particular,
Borel measurable.

\begin{proposition}[Induced primal distribution as a push-forward]\label{prop:primal-posterior}
Let $\mu^y$ be the dual posterior given by \eqref{eq:dualpost}. Then the push-forward measure
\begin{equation}\label{eq:nu}
  \nu^y := T_{\#}\mu^y = \mu^y \circ T^{-1}
\end{equation}
defines the induced primal distribution on $X$.

\end{proposition}

\begin{proof}
Continuity makes $T$ Borel measurable, so $B\mapsto\mu^y(T^{-1}(B))$ is countably additive on the Borel sets of $X$ and has total mass $\mu^y(Y)=1$.
\end{proof}

\begin{corollary}[Hellinger continuity of the induced primal distribution]
\label{cor:primal-hellinger}
Let $\nu^y=T_\#\mu^y$ be the induced primal distribution defined by
\eqref{eq:nu}. Then, for every $r>0$, there exists a constant $C(r)>0$
such that
\begin{equation}\label{eq:primal-lip}
d_{\mathrm{Hell}}(\nu^y,\nu^{y'})
\le
C(r)\|y-y'\|_Y
\end{equation}
for all $y,y'\in Y$ satisfying
$
\|y\|_Y,\|y'\|_Y<r.
$
\end{corollary}

\begin{proof}
Since $T$ is Borel measurable, contraction under push-forward and \eqref{eq:dual-lip} give
\[
 d_{\mathrm{Hell}}(\nu^y,\nu^{y'})
 \le d_{\mathrm{Hell}}(\mu^y,\mu^{y'})
 \le C(r)\|y-y'\|_Y
\]
for $\|y\|_Y,\|y'\|_Y<r$.
\end{proof}

\begin{figure}[!htb]
\centering
\includegraphics[width=.75\linewidth]{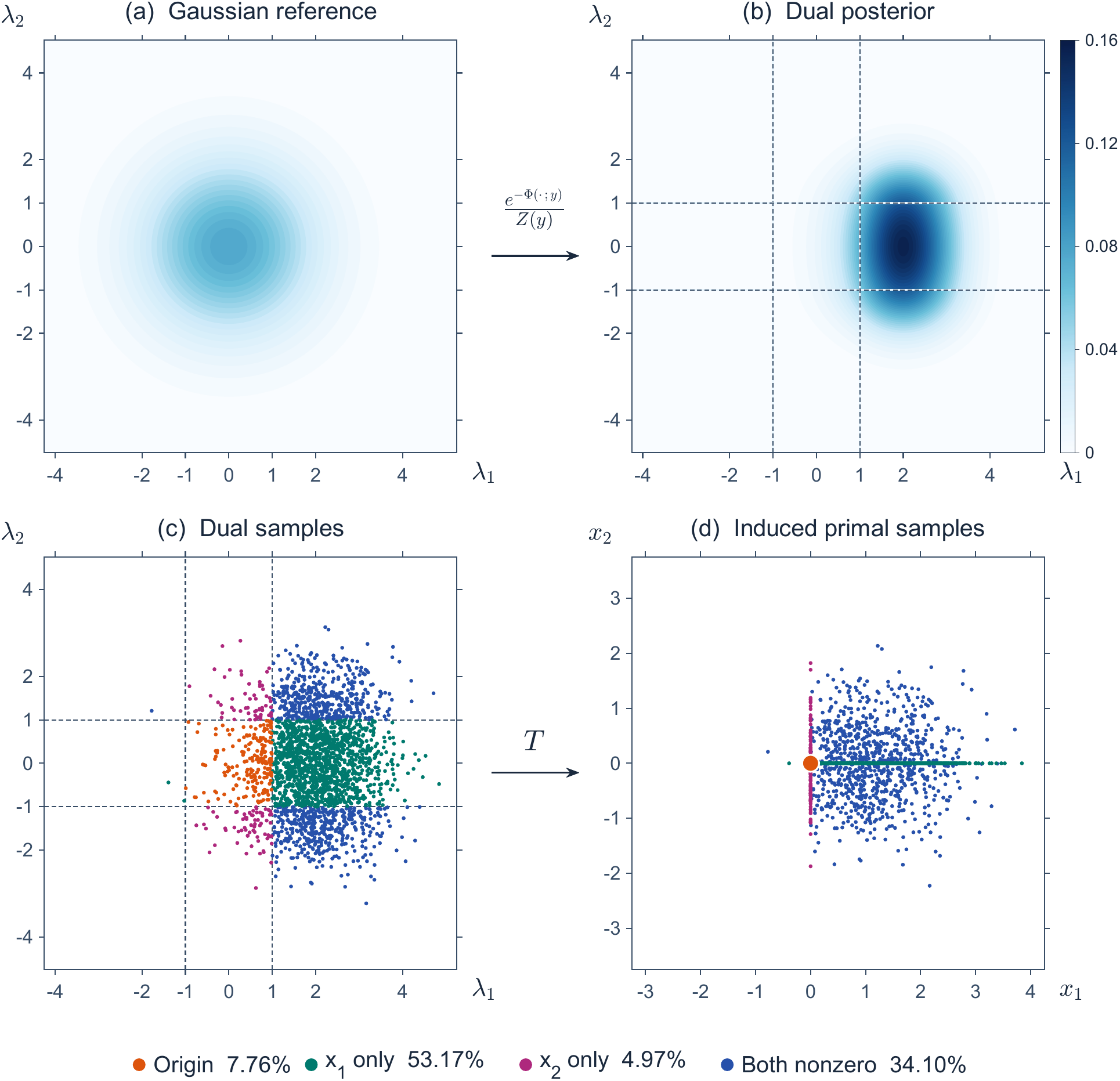}
\caption{The densities in (a) and (b) share a color scale. Dashed lines
mark $\lambda_i=\pm1$. Panel (c) shows $2{,}500$ independent draws from
$\mu^y$ obtained by rejection sampling. Panel (d) shows their images under
$T$ in matching colors. Percentages give probabilities under $\nu^y$
computed by quadrature.}
\label{fig:dual-soft-threshold}
\end{figure}

\begin{example}[Sparsity under the recovery map]
\label{ex:dual-soft-threshold}
Let $X=Y=\mathbb R^2$, $A=I_2$, and take exact data
$y=Ax^\dagger$ with $x^\dagger=(2,0)^\top$.
Fix $\sigma=1$ and $\mu_0=\mathcal N(0,2I_2)$.
For $\mathcal R(x)=\tfrac12\|x\|_2^2+\|x\|_1$, we have
\[
 \mathcal R^*(\lambda)=\tfrac12\sum_{i=1}^2(|\lambda_i|-1)_+^2,
 \qquad
 T_i(\lambda)=\operatorname{sign}(\lambda_i)(|\lambda_i|-1)_+ .
\]
Here $t_+=\max\{t,0\}$. Under $\mu^y$, the coordinates $\lambda_1$ and
$\lambda_2$ are independent with respective densities
\[
 \rho_i(t)\propto\exp\!\left(y_i t-\frac{t^2}{4}
                     -\frac{(|t|-1)_+^2}{2}\right),\qquad i=1,2.
\]
As Figure~\ref{fig:dual-soft-threshold} illustrates, $T$ maps the square
$[-1,1]^2$ to the origin and the four adjacent strips to the coordinate
axes. For $p_i=\int_{-1}^1 \rho_i(t)\,dt$, independence gives an atom of
mass $p_1p_2$ at the origin. On each of the four remaining regions,
$T$ is a translation, so $\nu^y$ is absolutely continuous off the axes.
The horizontal axis carries mass $p_2\approx 60.92\%$. Excluding the
origin gives the probability that a draw has the same support as
$x^\dagger$,
\[
 \nu^y\{x:x_1\ne0,\ x_2=0\}=(1-p_1)p_2\approx 53.17\%.
\]
\end{example}
\section{Dual Langevin algorithm for finite data}\label{sec:DULA}
\subsection{Finite-dimensional dual posterior}\label{sec:DULA-setup}

Let $\mathcal S:Y\to\mathbb R^d$ be a bounded linear observation operator
and set $\A=\mathcal S A$, so $\A^*=A^*\mathcal S^*$.
The dual variable now lies in $\mathbb R^d$, while $X$ may still be
infinite-dimensional. Write \[T(\lambda)=\nabla\mathcal R^*(\A^*\lambda)\]
and $C_T=\|\A\|/(2c_0)$ for the finite-data recovery map and its Lipschitz bound.
For data $y\in\mathbb R^d$, we apply the construction in \eqref{def:Phi} to $\A$ and obtain
\[\Phi_d(\lambda;y)=\sigma^{-1}(\mathcal R^*(\A^*\lambda)-\langle\lambda,y\rangle).\]
With a positive definite Gaussian covariance $\Sigma$, the negative
log-density relative to Lebesgue measure is, up to a constant,
$\Phi_d(\lambda;y)+\tfrac12\langle\Sigma^{-1}\lambda,\lambda\rangle$.
We use $\Sigma=\eta I_d$, $\eta>0$, and denote the resulting measure
by $\pi_d^y$. Its density is proportional to $e^{-J_\eta}$, where
\begin{equation}\label{eq:J_eta}
 J_\eta(\lambda)=\Phi_d(\lambda;y)+\frac{\|\lambda\|^2}{2\eta}.
\end{equation}
By Proposition~\ref{dgm.prop1}, $\mathcal R^*$ is Fr\'echet differentiable.
For any direction $h\in\mathbb R^d$, the chain rule and the definition
of the adjoint give
\[
 D(\mathcal R^*\circ\A^*)(\lambda)[h]
 =\langle\A^*h,T(\lambda)\rangle_{X^*,X}
 =\langle h,\A T(\lambda)\rangle_{\mathbb R^d}.
\]
Differentiating the linear data term and the quadratic term in
\eqref{eq:J_eta} then yields
\begin{equation}\label{eq:gradJ_eta}
 \nabla J_\eta(\lambda)=\frac{\A T(\lambda)-y}{\sigma}+\frac{\lambda}{\eta}.
\end{equation}
Thus the DULA gradient combines the scaled data residual at the
recovered point $T(\lambda)$ with the contribution $\lambda/\eta$
from the Gaussian reference measure.
We next quantify the strong convexity of $J_\eta$
and the Lipschitz continuity of its gradient.

\begin{lemma}\label{lem:lip-grad}
The potential $J_\eta$ is $\eta^{-1}$-strongly convex, with
\begin{equation}\label{eq:strong-convex}
 \langle\nabla J_\eta(u)-\nabla J_\eta(v),u-v\rangle
 \ge \eta^{-1}\|u-v\|^2,\qquad u,v\in\mathbb R^d.
\end{equation}
Its gradient is globally Lipschitz with constant
\begin{equation}\label{eq:L}
 L=\frac{\|\A\|^2}{2\sigma c_0}+\eta^{-1}.
\end{equation}
\end{lemma}
\begin{proof}
The conjugate term is convex, so the quadratic term in \eqref{eq:J_eta}
gives strong convexity. In \eqref{eq:gradJ_eta}, the map $\A T$ is
$\|\A\|C_T$-Lipschitz, which gives \eqref{eq:L}.
\end{proof}

\subsection{Langevin stochastic differential equation}\label{sec:SDE}
To sample from the dual posterior $\pi_d^y$, we consider the
overdamped Langevin diffusion associated with $J_\eta$,
governed by the stochastic differential equation
\begin{equation}\label{eq:SDE}
 d\Lambda_t=-\nabla J_\eta(\Lambda_t)\,dt+\sqrt{2}\,dW_t,
\end{equation}
where $W_t$ is standard Brownian motion in $\mathbb R^d$.
By Lemma~\ref{lem:lip-grad}, the drift $-\nabla J_\eta$ is
globally Lipschitz, so \eqref{eq:SDE} admits a unique strong solution for every
initial point \cite[Theorem~3.1]{Pavliotis2014}.
Write $P_t^*$ for the evolution of its law and $\mathcal W_2$ for the
quadratic Wasserstein distance on $\mathcal P_2(\mathbb R^d)$, the
probability measures with finite second moment.
For probability measures $\mu,\nu$ on $X$ with finite second moments,
we write
\[
 \mathcal W_{2,X}^2(\mu,\nu)
 =\inf_{\xi\in\Pi(\mu,\nu)}
   \int_{X\times X}\|u-v\|_X^2\,\xi(du,dv),
\]
where $\Pi(\mu,\nu)$ denotes the set of couplings of $\mu$ and $\nu$.
\begin{proposition}[Invariant measure and exponential convergence]\label{prop:invariant}
The measure $\pi_d^y$ is the unique invariant law in $\mathcal P_2(\mathbb R^d)$.
For every $\mu\in\mathcal P_2(\mathbb R^d)$,
\begin{equation}\label{eq:SDE-W2-convergence}
 \mathcal W_2(P_t^*\mu,\pi_d^y)\le e^{-t/\eta}\mathcal W_2(\mu,\pi_d^y),
 \qquad t\ge0.
\end{equation}
\end{proposition}
\begin{proof}
Strong convexity gives $J_\eta(\lambda)\ge\|\lambda\|^2/(4\eta)-C$
for some $C$, so the normalized density has finite second moment.
Lemma~\ref{lem:lip-grad} verifies the smoothness and strong convexity
hypotheses of \cite[Section~2]{DurmusMoulines2019}, with $m=\eta^{-1}$.
The Gibbs density is therefore invariant.
Let $(\Lambda_0,\widetilde\Lambda_0)$ be an optimal coupling of
$\mu$ and $\pi_d^y$. Drive both diffusions by the same Brownian motion,
independent of the initial pair. By invariance, $\widetilde\Lambda_t$ has
law $\pi_d^y$. Applying the synchronous coupling estimate underlying
\cite[Proposition~1(iii)]{DurmusMoulines2019} conditionally on the initial
pair and taking expectations gives
\begin{align*}
 \mathcal W_2^2(P_t^*\mu,\pi_d^y)
 \le \mathbb E\|\Lambda_t-\widetilde\Lambda_t\|^2
 \le e^{-2t/\eta}\mathbb E\|\Lambda_0-\widetilde\Lambda_0\|^2
 =e^{-2t/\eta}\mathcal W_2^2(\mu,\pi_d^y).
\end{align*}
Taking square roots yields \eqref{eq:SDE-W2-convergence}.
If $\mu\in\mathcal P_2(\mathbb R^d)$ is invariant, then $P_t^*\mu=\mu$,
so for any $t>0$ this estimate forces $\mathcal W_2(\mu,\pi_d^y)=0$.
\end{proof}
For fixed parameters, evolution time controls convergence to the sampling
equilibrium. In stochastic asymptotical regularization, the stopping time
itself serves as a regularization parameter \cite{ZhangChen2023,WangXia2026}.

\subsection{DULA algorithm and convergence}\label{sec:DULA_alg}

The Euler--Maruyama discretisation of the Langevin SDE \eqref{eq:SDE} with step size $\gamma > 0$ yields a discrete-time Markov chain $(\lambda_k)_{k\ge 0}$ defined by
\begin{equation}\label{eq:DULA_chain}
  \lambda_{k+1} = \lambda_k - \gamma \nabla J_\eta(\lambda_k) + \sqrt{2\gamma}\, W_{k+1},
\end{equation}
where $(W_k)_{k\ge 1}$ are independent standard Gaussian vectors in $\mathbb{R}^d$.  We assume that $\mathbb E\|\lambda_0\|^2<\infty$ and that
$\lambda_0$ is independent of the sequence $(W_k)_{k\ge1}$.
Define
\[
 T(\lambda):=\nabla\mathcal R^*(\A^*\lambda),
 \qquad x_k:=T(\lambda_k).
\]
With $y\in\mathbb R^d$
and $\sigma>0$, using \eqref{eq:gradJ_eta}, the update becomes
\begin{equation}\label{eq:DULA_coupled}
  \begin{cases}
    x_k = \nabla\mathcal{R}^*(\A^*\lambda_k),\\[2mm]
    \lambda_{k+1} = \bigl(1 - \frac{\gamma}{\eta}\bigr)\lambda_k - \frac{\gamma}{\sigma}(\A x_k - y) + \sqrt{2\gamma}\, W_{k+1}.
  \end{cases}
\end{equation}
We will call this iterative scheme the \textbf{Dual Unadjusted Langevin Algorithm (DULA)}. Its pseudo-code is presented in Algorithm~\ref{alg:DULA}.

\begin{algorithm}[htbp]
\caption{Dual Unadjusted Langevin Algorithm (DULA)}
\label{alg:DULA}
\begin{algorithmic}
\STATE \textbf{Input:} step size $\gamma>0$, $\eta>0$, $\sigma>0$, number of iterations $N$.
\STATE Initialize $\lambda_0 \in \mathbb{R}^d$.
\FOR{$k = 0, 1, \dots, N-1$}
  \STATE Sample $W_{k+1} \sim \mathcal{N}(0, I_d)$.
  \STATE $x_k = \nabla\mathcal{R}^*(\A^*\lambda_k)$.
  \STATE $\lambda_{k+1} = \bigl(1 - \frac{\gamma}{\eta}\bigr)\lambda_k - \frac{\gamma}{\sigma}(\A x_k - y) + \sqrt{2\gamma}\, W_{k+1}$.
\ENDFOR
\STATE {$x_N=\nabla\mathcal{R}^*(\A^*\lambda_N)$.}
\STATE \textbf{Output:} Dual iterates $(\lambda_k)_{k=1}^N$
and the primal variable $(x_k)_{k=1}^N$.
\end{algorithmic}
\end{algorithm}

DULA approximates sampling from the dual posterior $\pi_d^y$,
with corresponding primal target $\pi_X:=T_\#\pi_d^y$.
At a fixed step size, the absence of a Metropolis--Hastings
correction generally leads to a discretization bias
\cite{DurmusMoulines2019}.
Recall that $J_\eta$ is $\eta^{-1}$-strongly convex and that
$\nabla J_\eta$ is $L$-Lipschitz, with $L$ given by \eqref{eq:L}.
Let $\lambda^*$ denote the unique minimizer of $J_\eta$.
We first bound the second moments of the iterates around
$\lambda^*$ and its primal image.

\begin{theorem}[Second-moment bounds]\label{th:DULA_conv}
Let Assumption \ref{dgm.ass1} be fulfilled. Let $\lambda^* = \arg\min_{\lambda\in \mathbb{R}^d} J_\eta(\lambda)$ and set $x^* := \nabla \R^*(\A^* \lambda^*)$. Then, for any step size $0 < \gamma \le \frac{2}{1/\eta+L}$, the DULA iterates satisfy
\begin{align}
\mathbb{E}\left[\|\lambda_k - \lambda^*\|^2\right] &\le \left(1 - \frac{\gamma}{\eta}\right)^{2k}\,\mathbb{E} \left[\|\lambda_0 - \lambda^*\|^2\right] + \frac{2 \eta d}{2 - \gamma/\eta}, \label{eq:conv_MAP_lambda}\\
\mathbb{E}[\|x_k - x^*\|^2] &\le \frac{\|\A\|^2}{4 c_0^2}\left[\left(1 - \frac{\gamma}{\eta}\right)^{2k}\,\mathbb{E} \left[\|\lambda_0 - \lambda^*\|^2\right] +  \frac{2 \eta d}{(2 - \gamma/\eta)}\right]. \label{eq:conv_MAP_J}
\end{align}
\end{theorem}

\begin{proof}
Set $x^* := \nabla\R^*(\A^* \lambda^*)$. By the definition of $\lambda^*$ we have $\frac{\lambda^*}{\eta} + \frac{1}{\sigma}(\A x^* - y) = 0$. Thus, it follows from the updating formula of $\lambda_{k+1}$ that
\begin{align*}
\lambda_{k+1} - \lambda^* = \left(1- \frac{\gamma}{\eta}\right) (\lambda_k - \lambda^*) - \frac{\gamma}{\sigma} \A(x_k - x^*) + \sqrt{2\gamma} W_{k+1}.
\end{align*}
Since $W_{k+1}$ is independent of $\lambda_k$ and has law $\mathcal N(0,I_d)$, we obtain
\begin{align*}
\mathbb{E}\left[\|\lambda_{k+1} - \lambda^*\|^2\mid\lambda_k\right]
& = \left\|\left(1- \frac{\gamma}{\eta}\right) (\lambda_k - \lambda^*) - \frac{\gamma}{\sigma} \A(x_k - x^*)\right\|^2 +  2 \gamma \mathbb{E}\left[\|W_{k+1}\|^2\right] \\
& = \left(1- \frac{\gamma}{\eta}\right)^2 \|\lambda_k - \lambda^*\|^2
- 2 \left(1-\frac{\gamma}{\eta}\right) \frac{\gamma}{\sigma} \langle \lambda_k - \lambda^*, \A(x_k - x^*)\rangle \\
& \quad \, + \frac{\gamma^2}{\sigma^2} \|\A(x_k - x^*)\|^2 + 2\gamma d.
\end{align*}
Since $x_k = \nabla\R^*(\A^* \lambda_k)$ and $x^* = \nabla \R^*(\A^* \lambda^*)$, it follows from the subdifferential calculus that $\A^* \lambda_k \in \partial \R(x_k)$ and $\A^* \lambda^* \in \partial \R(x^*)$.  Strong convexity of $\R$ then gives
\begin{align*}
\langle \lambda_k - \lambda^*, \A(x_k - x^*)\rangle = \langle \A^*(\lambda_k - \lambda^*), x_k - x^*\rangle
\ge 2 c_0 \|x_k - x^*\|^2.
\end{align*}
Therefore
\begin{align*}
\mathbb{E}\left[\|\lambda_{k+1} - \lambda^*\|^2\mid\lambda_k\right]
& \leq \left(1- \frac{\gamma}{\eta}\right)^2 \|\lambda_k - \lambda^*\|^2
\\
&\quad - \left[4c_0\left(1-\frac{\gamma}{\eta}\right) \frac{\gamma}{\sigma} - \frac{\gamma^2}{\sigma^2} \|\A\|^2\right] \|x_k - x^*\|^2 + 2\gamma d.
\end{align*}
According to the choice of $\gamma$, after taking the full expectation we then obtain
\begin{align*}
\mathbb{E}\left[\|\lambda_{k+1} - \lambda^*\|^2 \right]
& \le \left(1- \frac{\gamma}{\eta}\right)^2 \mathbb{E}\left[\|\lambda_k - \lambda^*\|^2\right] + 2\gamma d.
\end{align*}
Summing the geometric series gives \eqref{eq:conv_MAP_lambda}. The primal bound \eqref{eq:conv_MAP_J} follows from $\|T(\lambda_k)-T(\lambda^*)\|_X\le C_T\|\lambda_k-\lambda^*\|$.
\end{proof}

\begin{theorem}[Non-asymptotic sampling error]\label{th:W2-cited}
Under Assumption~\ref{dgm.ass1}, let
$\mu_k=\Law(\lambda_k)$, with $\mu_0\in\mathcal P_2(\mathbb R^d)$,
and let $\nu_k=\Law(x_k)=T_\#\mu_k$ and $\pi_X=T_\#\pi_d^y$.
If $0<\gamma\le2/(1/\eta+L)$ and $q=1-\gamma/\eta$, then,
for every $k\ge0$,
\begin{align}
 \mathcal W_2(\mu_k,\pi_d^y)
 &\le q^k\mathcal W_2(\mu_0,\pi_d^y)
       +1.65\,L\eta\sqrt{\gamma d},\label{eq:DULA-cited-dual}\\
 \mathcal W_{2,X}(\nu_k,\pi_X)
 &\le C_T\left[q^k\mathcal W_2(\mu_0,\pi_d^y)
       +1.65\,L\eta\sqrt{\gamma d}\right].\label{eq:DULA-cited-primal}
\end{align}

\end{theorem}

\begin{proof}
By Proposition~\ref{dgm.prop1}, the finite-data recovery map
$T$ is $C_T$-Lipschitz with $C_T=\|\A\|/(2c_0)$.
By Lemma~\ref{lem:lip-grad},
$J_\eta$ is continuously differentiable, $\eta^{-1}$-strongly convex,
and has an $L$-Lipschitz gradient. Thus
\cite[Theorem~1(a)]{DalalyanKaragulyan2019} applies with
\[
 f=J_\eta,\qquad m=\eta^{-1},\qquad M=L,
 \qquad h=\gamma,\qquad p=d.
\]
Indeed, $\gamma\le2/(\eta^{-1}+L)<2/L$, the target density is
proportional to $e^{-J_\eta}$, and the iteration in that theorem
coincides with \eqref{eq:DULA_chain}. Its conclusion gives
\eqref{eq:DULA-cited-dual} directly.

The measures $\mu_k$ and $\pi_d^y$ have finite second moments by
Theorem~\ref{th:DULA_conv} and Proposition~\ref{prop:invariant}.
Their images under the Lipschitz map $T$ also have finite second moments.
For any $\theta\in\Pi(\mu_k,\pi_d^y)$, the measure
$(T,T)_\#\theta$ couples $\nu_k$ and $\pi_X$, and hence
\[
 \mathcal W_{2,X}^2(\nu_k,\pi_X)
 \le\int\|T(u)-T(v)\|_X^2\,\theta(du,dv)
 \le (C_T)^2\int\|u-v\|^2\,\theta(du,dv).
\]
{Taking the infimum over couplings and then square roots gives $\mathcal W_{2,X}(\nu_k,\pi_X)\le C_T\mathcal W_2(\mu_k,\pi_d^y)$, to which \eqref{eq:DULA-cited-dual} applies.}
\end{proof}

\subsection{Regularization perspective and small-noise behavior}\label{sec:small-noise}

We first interpret the proposed dual posterior from a Tikhonov
regularization perspective through its maximum a posteriori (MAP)
estimate. The following proposition shows that applying the recovery
map to the dual MAP estimate yields the Tikhonov minimizer, with
effective regularization parameter $\alpha=\sigma/\eta$.
This correspondence motivates the parameter scaling used below
to study small-noise consistency.
\begin{proposition}[Connection between dual MAP and variational regularization]\label{prop:MAP_var}
Let Assumption~\ref{dgm.ass1} hold. The dual MAP estimate $\lambda^* = \arg\min_{\lambda \in \mathbb{R}^d} J_\eta(\lambda)$ induces the primal point $x^* := \nabla\mathcal{R}^*(\mathbf{A}^*\lambda^*)$. Then, $x^*$ is the unique minimizer of the classical Tikhonov variational regularization problem
\begin{equation}\label{eq:tikh_reg}
    \min_{x \in X} \left\{ \frac{1}{2}\|\mathbf{A}x - y\|^2 + \alpha \mathcal{R}(x) \right\},
\end{equation}
with the effective regularization parameter given by
\begin{equation}\label{eq:alpha_eff}
    \alpha = \frac{\sigma}{\eta}.
\end{equation}
\end{proposition}

\begin{proof}
Strong convexity of $\mathcal R$ gives continuous differentiability of $\mathcal R^*$, and hence of $J_\eta$. The quadratic term $\|\lambda\|^2/(2\eta)$ from the Gaussian reference measure makes $J_\eta$ strongly convex. Thus, its unique global minimizer $\lambda^*$ satisfies the first-order optimality condition $\nabla J_\eta(\lambda^*) = 0$.
From {\eqref{eq:gradJ_eta}}, we have
\[
\nabla J_\eta(\lambda^*) = \frac{\mathbf{A}T(\lambda^*)- y}{\sigma} + \frac{\lambda^*}{\eta} = 0.
\]
Let $x^* := T(\lambda^*)$. Rearranging the above equation yields
$
\lambda^* = \frac{\eta}{\sigma}(y - \mathbf{A}x^*).
$
On the other hand, by the Fenchel-Young identity, the relationship $x^* = \nabla\mathcal{R}^*(\mathbf{A}^*\lambda^*)$ is equivalent to the subdifferential inclusion $\mathbf{A}^*\lambda^* \in \partial\mathcal{R}(x^*)$.
Then we can get
\[
 0\in\mathbf A^*(\mathbf A x^*-y)+(\sigma/\eta)\partial\mathcal R(x^*).
\]
This is the optimality condition for \eqref{eq:tikh_reg} with $\alpha=\sigma/\eta$. Strong convexity gives uniqueness.
\end{proof}

The relation $\alpha=\sigma/\eta$ allows us to draw on classical
parameter choice rules for Tikhonov regularization.
Let $y=y^\delta$ with $\|y^\delta-y^\dagger\|\le\delta$.
Under the source condition used below, choosing
$\alpha_\delta\asymp\delta$ balances the terms
$\delta^2/\alpha_\delta$ and $\alpha_\delta$ in the
reconstruction error bound; see \cite{skhk12}.
Motivated by this choice, we set
\begin{equation}\label{eq:param-scaling}
 \sigma=\delta^2,\qquad \eta=c_\eta\delta,
 \qquad c_\eta>0,
\end{equation}
where $c_\eta$ is independent of $\delta$.  Then $\alpha_\delta=\delta/c_\eta$, while $\eta\to0$ also controls the fluctuation term in the second-moment bound \eqref{eq:conv_MAP_J}.

Under this scaling, the Lipschitz constant $L_\delta$ of the dual gradient $\nabla J_\eta$ in \eqref{eq:L} becomes dependent on $\delta$. Recall that $C_T=\|\mathbf A\|/(2c_0)$, substituting \eqref{eq:param-scaling} into \eqref{eq:L} yields
\begin{equation}\label{eq:L_delta}
    L_\delta = \frac{\|\mathbf{A}\|^2}{2 c_0 \delta^2} + \frac{1}{c_\eta \delta} = \frac{1}{\delta^2} \left( C_T \|\mathbf A\| + \frac{\delta}{c_\eta} \right).
\end{equation}
For $0<\gamma_\delta\le 2/(\eta^{-1}+L_\delta)$,
the initialization term in Theorem~\ref{th:W2-cited} decays as
$(q_\delta)^k$, where $q_\delta=1-\gamma_\delta/\eta$.
The following lemma quantifies this decay under the noise scaling
\eqref{eq:param-scaling}.

\begin{lemma}[Step size and contraction rate under noise scaling]\label{lem:param_lemma}
Under \eqref{eq:param-scaling}, fix $\theta\in(0,1]$
independently of $\delta$ and choose
\begin{equation}\label{eq:gamma_delta}
    \gamma_\delta = \frac{\theta}{L_\delta} =\frac{\theta \delta^2}{C_T\|\mathbf{A}\| + \delta/c_\eta}.
\end{equation}
Then $0<\gamma_\delta\le 2/(\eta^{-1}+L_\delta)$ as required
by Theorem~\ref{th:DULA_conv}, and $q_\delta\in(0,1)$ satisfies
\[
 q_\delta=1-\frac{\theta\delta}{c_\eta C_T\|\mathbf A\|+\delta},
 \qquad (q_\delta)^k\le
 \exp\!\left(-\frac{k\theta\delta}{c_\eta C_T\|\mathbf A\|+\delta}\right)
 \quad(k\ge1).
\]
As $\delta\to0$, the step size and contraction factor satisfy
\[
 \frac{\gamma_\delta}{\delta^2}\longrightarrow
 \frac{\theta}{C_T\|\mathbf A\|},
 \qquad
 \frac{1-q_\delta}{\delta}\longrightarrow
 \frac{\theta}{c_\eta C_T\|\mathbf A\|}.
\]
Thus $\gamma_\delta\asymp\delta^2$ and $1-q_\delta\asymp\delta$.
In particular, for any fixed $\rho\in(0,1)$, the smallest integer
$k_\rho(\delta)$ satisfying $(q_\delta)^{k_\rho(\delta)}\le\rho$ obeys
\[
 k_\rho(\delta)\sim
 \frac{c_\eta C_T\|\mathbf A\|}{\theta\delta}
 \log\frac1\rho.
\]
Hence reducing the contraction factor $(q_\delta)^k$ to a fixed
level requires a number of iterations of order $\delta^{-1}$.
\end{lemma}
\begin{proof}
Since $L_\delta\ge\eta^{-1}$,
\[
 0<\gamma_\delta=\frac{\theta}{L_\delta}
 \le\frac1{L_\delta}\le\frac2{\eta^{-1}+L_\delta}.
\]
Substitution of $\eta=c_\eta\delta$ gives
$\gamma_\delta/\eta=\theta\delta/(c_\eta C_T\|\mathbf A\|+\delta)\in(0,1)$.
The exponential estimate follows from $1-s\le e^{-s}$ for
$s\in[0,1]$. The stated asymptotic orders
follow directly from the explicit formulas. Finally, $k_\rho(\delta)=\lceil\log(1/\rho)/(-\log q_\delta)\rceil$ and $-\log q_\delta\sim1-q_\delta$ give the iteration estimate.
\end{proof}

For $x_k^\delta=T(\lambda_k^\delta)$, define the retained sample
average after $k_\delta$ burn-in iterations by
\begin{equation}\label{eq:primal-sample-average}
 \widehat x_\delta
=\frac1{N_\delta}\sum_{j=1}^{N_\delta}x_{k_\delta+j}^\delta,
 \qquad N_\delta\ge1.
\end{equation}
The following theorem gives small-noise consistency of the
reconstructions and their sample averages.

\begin{theorem}[Small-noise consistency of the primal iterates]
\label{thm:primal-consistency}
Assume the setting of Theorem~\ref{th:DULA_conv}, with fixed
$d$, $\mathbf A$ and $\mathcal R$.
Let $x^\dagger\in X$ and $w^\dagger\in\mathbb R^d$ satisfy
\begin{equation}\label{eq:consistency-source}
 \mathbf A x^\dagger=y^\dagger,\qquad
 \mathbf A^*w^\dagger\in\partial\mathcal R(x^\dagger),\qquad
 \|y^\delta-y^\dagger\|\leq\delta.
\end{equation}
For $0<\delta<1$, use the parameter scaling
\eqref{eq:param-scaling} and the step size \eqref{eq:gamma_delta},
with fixed $c_\eta>0$ and $0<\theta\leq1$.
Let $\lambda_k^\delta$ be the resulting DULA iterates, and set
\[
 x_k^\delta=T(\lambda_k^\delta)
 =\nabla\mathcal R^*(\mathbf A^*\lambda_k^\delta),
 \qquad \nu_k^\delta=\mathrm{Law}(x_k^\delta).
\]
Use the same deterministic initial point $\lambda_0^\delta=\lambda_0\in\mathbb R^d$ for all $\delta$. Suppose that the burn-in lengths
$k_\delta\in\mathbb N_0$ satisfy
\begin{equation}\label{eq:consistency-initial}
 k_\delta\delta\longrightarrow\infty
 \quad\text{as }\delta\to0.
\end{equation}
Then
\begin{equation}\label{eq:primal-small-noise-convergence}
 \mathcal W_{2,X}(\nu_{k_\delta}^\delta,\mathfrak d_{x^\dagger})
 =\left(\mathbb E\|x_{k_\delta}^\delta-x^\dagger\|_X^2\right)^{1/2}
 \longrightarrow0
 \quad\text{as }\delta\to0,
\end{equation}
where $\mathfrak d_{x^\dagger}$ denotes the Dirac measure at $x^\dagger$.
Moreover,
\begin{equation}\label{eq:retained-primal-convergence}
 \sup_{j\geq1}
 \mathcal W_{2,X}(\nu_{k_\delta+j}^\delta,\mathfrak d_{x^\dagger})
 \longrightarrow0
 \quad\text{as }\delta\to0.
\end{equation}
For any deterministic integers $N_\delta\geq1$, the sample average
\eqref{eq:primal-sample-average} satisfies
\begin{equation}\label{eq:primal-average-consistency}
 \mathbb E\|\widehat x_\delta-x^\dagger\|_X^2\longrightarrow0
 \quad\text{as }\delta\to0.
\end{equation}
\end{theorem}
\begin{proof}
Let $\lambda_\delta^*$ be the unique minimizer of the corresponding dual potential $J_\eta$.
Set
\[
x_\delta^*=T(\lambda_\delta^*)
=\nabla\mathcal R^*(\mathbf A^*\lambda_\delta^*),
\qquad
\alpha_\delta=\frac{\sigma}{\eta}
=\frac{\delta}{c_\eta}.
\]
By Proposition~\ref{prop:MAP_var}, $x_\delta^*$ minimizes the
regularized objective with parameter $\alpha_\delta$.
Under the prescribed scaling, the discretization term $1.65\,L_\delta\eta\sqrt{\gamma_\delta d}$ in \eqref{eq:DULA-cited-dual} is of order one for fixed $d$. We therefore estimate the reconstruction error directly by combining the regularization error at $x_\delta^*$ with the second-moment bound for the iterates around $x_\delta^*$.

\medskip
\noindent\textbf{Step 1: Convergence rate of the regularized solution.} By the minimality of $x_\delta^*$,
\[
 \frac12\|\mathbf A x_\delta^*-y^\delta\|^2
 +\alpha_\delta\mathcal R(x_\delta^*)
 \leq \frac12\|y^\delta-y^\dagger\|^2
 +\alpha_\delta\mathcal R(x^\dagger).
\]
Let $D_{\mathcal R}^{\xi^\dagger}(\cdot,x^\dagger)$ denote the
Bregman distance associated with $\mathcal R$ at $x^\dagger$,
where $\xi^\dagger=\mathbf A^*w^\dagger\in\partial\mathcal R(x^\dagger)$.
Following the standard source-condition argument for convex Tikhonov
regularization (see \cite{skhk12}), the preceding minimality inequality
and $\mathbf A x^\dagger=y^\dagger$ give
\begin{align*}
 \frac12\|\mathbf A x_\delta^*-y^\delta\|^2 +\alpha_\delta D_{\mathcal R}^{\xi^\dagger}(x_\delta^*,x^\dagger)
 &\leq \frac{\delta^2}{2}
 -\alpha_\delta\langle w^\dagger,\mathbf A x_\delta^*-y^\delta\rangle
 -\alpha_\delta\langle w^\dagger,y^\delta-y^\dagger\rangle\\
 &\leq \frac{\delta^2}{2} + \frac12\|\mathbf A x_\delta^*-y^\delta\|^2
 +\frac{\alpha_\delta^2}{2}\|w^\dagger\|^2
 +\alpha_\delta\delta\|w^\dagger\|,
\end{align*}
where the last step uses Young's inequality and the noise bound.
With $\alpha_\delta=\delta/c_\eta$ and using the strong convexity of
$\mathcal R$, we obtain
\begin{equation}\label{eq:map-small-noise-bound}
 \|x_\delta^*-x^\dagger\|_X^2
 \leq \frac{1}{c_0} D_{\mathcal R}^{\xi^\dagger}(x_\delta^*,x^\dagger)
 \leq\frac{\delta}{c_0}
 \left(\frac{c_\eta}{2}+\|w^\dagger\|
 +\frac{\|w^\dagger\|^2}{2c_\eta}\right).
\end{equation}

\medskip
\noindent\textbf{Step 2: Bounding the Wasserstein distance.}
Next, we use $x_\delta^*$ as an intermediate point to separate the
error of the stochastic iterates from the regularization error.
Since the second marginal of any coupling with
$\mathfrak d_{x^\dagger}$ equals $x^\dagger$ almost surely,
the Wasserstein distance below is the root mean square error.
For every $k\geq0$, Minkowski's inequality gives
\[
 \mathcal W_{2,X}(\nu_k^\delta,\mathfrak d_{x^\dagger})
 =\left(\mathbb E\|x_k^\delta-x^\dagger\|_X^2\right)^{1/2}
 \leq\left(\mathbb E\|x_k^\delta-x_\delta^*\|_X^2\right)^{1/2}
 +\|x_\delta^*-x^\dagger\|_X.
\]
The second-moment bound \eqref{eq:conv_MAP_J} implies
\[
\mathbb E\|x_k^\delta-x_\delta^*\|_X^2
 \leq (C_T)^2\left[
 (q_\delta)^{2k}\|\lambda_0-\lambda_\delta^*\|^2
 +\frac{2\eta d}{2-\gamma_\delta/\eta}
 \right].
\]
Combining these estimates and using
$\sqrt{u+v}\leq\sqrt u+\sqrt v$ for $u,v\geq0$, we obtain
\begin{equation}\label{eq:primal-consistency-bound}
\begin{aligned}
 \mathcal W_{2,X}(\nu_k^\delta,\mathfrak d_{x^\dagger})
 \leq C_T(q_\delta)^k
 \|\lambda_0-\lambda_\delta^*\|+C_T\left(\frac{2\eta d}{2-\gamma_\delta/\eta}\right)^{1/2}
 +\|x_\delta^*-x^\dagger\|_X.
\end{aligned}
\end{equation}
Since $\gamma_\delta/\eta\leq1$ and $\eta=c_\eta\delta$,
the second term is at most $C_T\sqrt{2c_\eta d\delta}$.
Together with \eqref{eq:map-small-noise-bound}, this shows that
the last two terms are $O(\sqrt\delta)$ for fixed $d$.

It remains to control the initialization term. To this end, we show that $\lambda_\delta^*$ is uniformly bounded.
By the source condition $\mathbf A^*w^\dagger\in\partial\mathcal R(x^\dagger)$
and conjugate duality, we have
\[
 T(w^\dagger)=\nabla\mathcal R^*(\mathbf A^*w^\dagger)=x^\dagger.
\]
Using $\mathbf A x^\dagger=y^\dagger$ in the gradient formula gives
\[
 \nabla J_\eta(w^\dagger)
 =\frac{\mathbf A T(w^\dagger)-y^\delta}{\sigma}
 +\frac{w^\dagger}{\eta}
 =\frac{y^\dagger-y^\delta}{\sigma}+\frac{w^\dagger}{\eta}.
\]
Since $J_\eta$ is $\eta^{-1}$-strongly convex and
$\nabla J_\eta(\lambda_\delta^*)=0$, strong monotonicity
\eqref{eq:strong-convex}   yields
\begin{align*}
 \frac1\eta\|\lambda_\delta^*-w^\dagger\|^2
 \leq
 \langle\nabla J_\eta(\lambda_\delta^*)-\nabla J_\eta(w^\dagger),
             \lambda_\delta^*-w^\dagger\rangle
 \leq\|\nabla J_\eta(w^\dagger)\|
       \|\lambda_\delta^*-w^\dagger\|.
\end{align*}
Hence $
 \|\lambda_\delta^*-w^\dagger\|
 \leq\eta\|\nabla J_\eta(w^\dagger)\|.
$
Consequently, the noise bound and the parameter scaling give
\[
 \|\lambda_\delta^*-w^\dagger\|
 \leq\frac{\eta}{\sigma}\|y^\delta-y^\dagger\|
       +\|w^\dagger\|
 \leq\frac{\eta\delta}{\sigma}+\|w^\dagger\|
 =c_\eta+\|w^\dagger\|.
\]
Finally, the triangle inequality gives
\begin{equation}\label{eq:dual-minimizer-bound}
 \|\lambda_\delta^*\|
 \leq\|\lambda_\delta^*-w^\dagger\|+\|w^\dagger\|
 \leq c_\eta+2\|w^\dagger\|.
\end{equation}
Since $\lambda_0$ is fixed, \eqref{eq:dual-minimizer-bound} gives
$\|\lambda_0-\lambda_\delta^*\|\leq
\|\lambda_0\|+c_\eta+2\|w^\dagger\|=:C$.
By Lemma~\ref{lem:param_lemma}, $\gamma_\delta/\eta\asymp\delta$.
Hence \eqref{eq:consistency-initial} and $1-s\leq e^{-s}$ imply
\[
 (q_\delta)^{k_\delta}\|\lambda_0-\lambda_\delta^*\|
 \leq C\exp\!\left(-k_\delta\frac{\gamma_\delta}{\eta}\right)
 \longrightarrow0
 \qquad\text{as }\delta\to0.
\]

Taking $k=k_\delta$ and using the preceding initialization estimate in \eqref{eq:primal-consistency-bound}
proves \eqref{eq:primal-small-noise-convergence}.
Moreover, $(q_\delta)^{k_\delta+j}\leq (q_\delta)^{k_\delta}$ for all $j\geq1$,
so the same bound gives the uniform convergence in
\eqref{eq:retained-primal-convergence}.

\medskip
\noindent\textbf{Step 3: Consistency of the sample average.} By the definition of $\widehat{x}_\delta$ in
\eqref{eq:primal-sample-average} and the convexity of the
squared norm, we obtain
\begin{align*}
\mathbb E\|\widehat{x}_\delta-x^\dagger\|_X^2
\leq
\frac{1}{N_\delta}
\sum_{j=1}^{N_\delta}
\mathbb E
\|x_{k_\delta+j}^\delta-x^\dagger\|_X^2
\leq
\sup_{j\geq1}
\mathcal W_{2,X}^2
\left(
\nu_{k_\delta+j}^\delta,
\mathfrak d_{x^\dagger}
\right)
\longrightarrow0.
\end{align*}
The estimate holds for dependent samples as well.
\end{proof}

\begin{corollary}[Small-noise convergence rates]\label{cor:primal-rates}
Retain the model, source condition, parameter choices and fixed
deterministic initialization of Theorem~\ref{thm:primal-consistency}.
For all sufficiently small $\delta>0$, choose $k_\delta$ so that
\begin{equation}\label{eq:rate-burnin}
 k_\delta\geq
 \left\lceil
 \frac{c_\eta C_T\|\mathbf A\|+\delta}{2\theta\delta}
 \log \left(\frac1\delta\right)
 \right\rceil.
\end{equation}
Then, as $\delta\to0$,
\begin{equation}\label{eq:primal-W2-rate}
 \sup_{j\geq0}
 \mathcal W_{2,X}(\nu_{k_\delta+j}^\delta,\mathfrak d_{x^\dagger})
 =O(\sqrt\delta).
\end{equation}
For any deterministic integers $N_\delta\geq1$, the sample average
defined in \eqref{eq:primal-sample-average} satisfies
\begin{equation}\label{eq:primal-average-rate}
 \mathbb E\|\widehat x_\delta-x^\dagger\|_X^2=O(\delta),
\end{equation}
with a bound independent of $N_\delta$. The right-hand side of \eqref{eq:rate-burnin} is of order $\delta^{-1}\log(1/\delta)$ and ensures $k_\delta\delta\to\infty$.
\end{corollary}

\begin{proof}
By Lemma~\ref{lem:param_lemma} and \eqref{eq:rate-burnin},
\[
 (q_\delta)^{k_\delta}
 \leq\exp\!\left(
 -\frac{k_\delta\theta\delta}
 {c_\eta C_T\|\mathbf A\|+\delta}\right)
 \leq\sqrt\delta.
\]
Since $\lambda_0$ is fixed, \eqref{eq:dual-minimizer-bound} gives
\begin{equation}\label{eq:rate-initial}
 (q_\delta)^{k_\delta}\|\lambda_0-\lambda_\delta^*\|
 \leq(\|\lambda_0\|+c_\eta+2\|w^\dagger\|)\sqrt\delta.
\end{equation}
The last two terms in \eqref{eq:primal-consistency-bound}
are $O(\sqrt\delta)$ for fixed $d$.
Together with \eqref{eq:rate-initial} and
$(q_\delta)^{k_\delta+j}\leq(q_\delta)^{k_\delta}$ for $j\geq0$,
this proves \eqref{eq:primal-W2-rate}.

Applying the sample-average bound from Step~3 of Theorem~\ref{thm:primal-consistency} and squaring the uniform estimate \eqref{eq:primal-W2-rate} gives \eqref{eq:primal-average-rate}, with a constant independent of $N_\delta$.
\end{proof}

Taking the  length $k_\delta$ equal to the lower bound
in \eqref{eq:rate-burnin} gives $k_\delta\asymp\delta^{-1}\log(1/\delta)$
and hence $k_\delta\delta\to\infty$. This choice reduces the initialization
term in \eqref{eq:primal-consistency-bound} to $O(\sqrt\delta)$, matching
the bounds on the fluctuation and regularization terms.
Corollary~\ref{cor:primal-rates} thus gives an $O(\sqrt\delta)$ rate in
$2$-Wasserstein distance for the laws of the primal iterates and an
$O(\delta)$ mean-square error bound for their sample average.
\section{Numerical experiments}
\label{sec:num}

We evaluate the Dual Unadjusted Langevin Algorithm (DULA) on a seismic travel-time tomography problem and a computed tomography reconstruction problem, and compare its performance with the Moreau--Yosida Unadjusted Langevin Algorithm (MYULA) \cite{DMM18}. A brief description of the two algorithms is given in the following.  %

\subsection{DULA and MYULA}
\label{sec:DULA-exp}

Write $\A:\mathbb R^n\to\mathbb R^d$ for the discrete forward
operator, where $n$ is the number of unknowns and $d$ the number of
observations.

With $y=y^\delta$ and $\sigma=\sigma_D$,
\eqref{eq:J_eta} gives the dual posterior density
\[
\rho_D(\lambda) \propto \exp\left(-\frac{1}{\sigma_D}\left(\mathcal{R}^*(\A^*\lambda) - \langle \lambda, y^\delta\rangle\right) - \frac{1}{2\eta}\|\lambda\|^2\right).
\]
For each dual iterate $\lambda$ generated by
Algorithm~\ref{alg:DULA}, the corresponding primal variable
is recovered as $x=\nabla\mathcal R^*(\A^*\lambda)$.
By the Fenchel--Young identity, evaluating this gradient
is equivalent to solving the convex optimization problem
\[
x = \nabla\mathcal{R}^*(\A^*\lambda) = \arg\min_{z\in X}\bigl\{\mathcal{R}(z) - \langle \A^*\lambda,\,z\rangle\bigr\}.
\]
For the strongly convex functional $\mathcal{R}$ used in our experiments, this subproblem admits either a closed-form solution or an efficient numerical scheme.

If the sought solution is sparse, we adopt the elastic-net regularizer
\begin{equation}\label{eqn:R_L1}
    \mathcal{R}(x)=\frac{1}{2\beta}\|x\|_2^2 + \|x\|_1,
\end{equation}
which combines a quadratic penalty with an $\ell_1$ penalty and satisfies Assumption \ref{dgm.ass1} with strong convexity constant $c_0 = 1/(2\beta)$. The solution to the corresponding Legendre--Fenchel
minimization problem has the explicit form
\begin{equation}\label{l2+l1}
   \begin{aligned}
    x
    &= \arg\min_{z}\Bigl\{\frac{1}{2\beta}\|z - \beta \A^*\lambda\|_2^2 + \|z\|_1\Bigr\}
     = \beta \operatorname{sign}(\A^*\lambda)\max(|\A^*\lambda|-1,\,0).
    \end{aligned}
\end{equation}

If the sought solution is piecewise constant, we employ the total variation regularizer
\begin{equation}\label{eqn:R_TV}
    \mathcal{R}(x)=\frac{1}{2\beta}\|x\|_2^2 + |x|_{\mathrm{TV}},
\end{equation}
with the discrete isotropic total variation. This $\R$ also satisfies Assumption \ref{dgm.ass1} with $c_0 = 1/(2\beta)$. The associated Legendre--Fenchel minimization problem becomes the TV denoising problem
\begin{equation}\label{Dual:TV}
x = \arg\min_{z}\Bigl\{\frac{1}{2\beta}\|z - \beta \A^*\lambda\|_2^2 + |z|_{\mathrm{TV}}\Bigr\},
\end{equation}
for which many efficient algorithms have been developed, including the fast iterative shrinkage-thresholding algorithm, the alternating direction method of multipliers, and the primal dual hybrid gradient (PDHG) method \cite{bt09,HY2015,Jin2025,ZC2008}.

\medskip
MYULA offers an alternative approach to handling nonsmooth
penalties and constraints in Langevin sampling. It applies
Moreau--Yosida regularization in the primal space.
Consider a target density $\rho_M(x)\propto e^{-f(x)-g(x)}$,
assume that $f$ is convex and differentiable with $L_f$-Lipschitz gradient,
and $g$ is proper, lower semicontinuous and convex, but possibly
nonsmooth. For $\theta>0$, MYULA replaces $g$ by its Moreau--Yosida envelope
\[
g^\theta(x)=\min_{y\in\mathbb{R}^n}\Bigl\{g(y)+\frac{1}{2\theta}\|x-y\|^2\Bigr\},
\]
which is convex, continuously differentiable.
The envelope is convex and has a $1/\theta$-Lipschitz gradient
\begin{equation}\label{eq:num-Moreau-gradient}
 \nabla g^\theta(x)=\frac1\theta
             \bigl(x-\operatorname{prox}_g^\theta(x)\bigr),
\end{equation}
where $\operatorname{prox}_g^\theta(x)$ denotes the unique $y$
attaining the minimum in the definition of $g^\theta(x)$.
The smoothed density $\rho_M^\theta\propto\exp(-f-g^\theta)$
converges to $\rho_M$ in total variation as $\theta\downarrow0$
\cite{DMM18}. Applying the Euler--Maruyama scheme to the Langevin
diffusion with potential $f+g^\theta$ gives
\[
X_{k+1}=\Bigl(1-\frac{\gamma}{\theta}\Bigr)X_k-\gamma\nabla f(X_k)+\frac{\gamma}{\theta}\operatorname{prox}_g^\theta(X_k)+\sqrt{2\gamma}\,W_{k+1},
\]
where $\gamma>0$ is the step size, $\{W_k\}$ are i.i.d.~standard Gaussian vectors.
The process is summarized in Algorithm \ref{algo:MYULA}.

\begin{algorithm}[htbp]
\caption{Moreau--Yosida Unadjusted Langevin Algorithm (MYULA)}
\label{algo:MYULA}
\begin{algorithmic}
\STATE \textbf{Input:} $X_0\in\mathbb{R}^n$, step size $\gamma>0$, Moreau--Yosida parameter $\theta>0$, number of iterations $N$.
\FOR{$k = 0,1,\dots,N-1$}
  \STATE Draw $W_{k+1}\sim\mathcal{N}(0,I_n)$.
  \STATE $X_{k+1} = \bigl(1-\frac{\gamma}{\theta}\bigr)X_k - \gamma\nabla f(X_k) + \frac{\gamma}{\theta}\operatorname{prox}_g^\theta(X_k) + \sqrt{2\gamma}\,W_{k+1}$.
\ENDFOR
\STATE \textbf{Output:} samples $\{X_1,\dots,X_N\}$.
\end{algorithmic}
\end{algorithm}
The baseline uses
\begin{equation}\label{eq:num-MYULA-model}
 f(x)=\frac1{2\sigma_M}\|\A x-y^\delta\|^2,
 \qquad g(x)=\alpha\Psi(x),
\end{equation}
where $\alpha>0$ controls the strength of the prior penalty.
The corresponding MAP problem is equivalent to minimizing
\[
\frac12\|\A x-y^\delta\|^2+\sigma_M\alpha\Psi(x).
\]

To relate the DULA recovery step to the MYULA update, let
$\mathcal R(x)=\|x\|^2/(2\beta)+\Psi(x)$. Completing the square in
the definition of $\mathcal R^*$ gives
\begin{equation}\label{eq:conjugate-prox-identity}
 \begin{aligned}
 \nabla\mathcal R^*(v)
 &=\operatorname*{arg\,min}_{z\in\mathbb R^n}
       \left\{\Psi(z)+\frac1{2\beta}\|z-\beta v\|^2\right\}
 =\operatorname{prox}_{\Psi}^{\beta}(\beta v).
 \end{aligned}
\end{equation}
For the MYULA penalty $g=\alpha\Psi$ in
\eqref{eq:num-MYULA-model}, dividing the proximal objective by
$\alpha>0$ similarly yields
\begin{equation}\label{eq:MYULA-prox-rescaling}
 \operatorname{prox}_g^\theta(u)
 =\operatorname{prox}_{\Psi}^{\theta\alpha}(u).
\end{equation}
Consequently, the DULA recovery map can also be written as
\begin{equation}\label{eq:DULA-MYULA-prox-link}
  \nabla\mathcal R^*(\A^*\lambda)=\operatorname{prox}_{\Psi}^{\beta}(\beta\A^*\lambda)
 =\operatorname{prox}_g^{\beta/\alpha}(\beta\A^*\lambda).
\end{equation}
Thus the methods can use the same proximal solver with
different inputs and parameters. Since their targets generally differ,
our comparison of reconstruction accuracy and sample spread does not
measure sampling efficiency for a common target.
\begin{remark}[Structure of individual samples]\label{rem:sample-structure}
DULA applies the proximal map after perturbing the dual
variable, so an $\ell_1$ penalty can yield exactly zero coefficients
in the penalized basis. In MYULA, the nondegenerate Gaussian perturbation
follows the primal drift update, so each coefficient of an updated sample
in any fixed orthonormal basis is nonzero almost surely.
\end{remark}

\subsection{Parameter selection and experimental protocol}\label{sec:num-protocol}
In both experiments, the additive noise has distribution
$\mathcal N(0,\varepsilon^2 I_d)$.
For MYULA, we set
$
 \sigma_M=\varepsilon^2,
 \alpha=0.9^{-j_M}.
$
With $\sigma_M$ equal to the noise variance per observation, the data
term $f(x)=\|\A x-y^\delta\|^2/(2\varepsilon^2)$ in
\eqref{eq:num-MYULA-model} coincides with the Gaussian negative
log-likelihood up to a constant independent of $x$
\cite{DurmusMoulinesPereyra2022}. For DULA, we use the small-noise scaling in \eqref{eq:param-scaling}
as a guide and set
$
 \sigma_D=\frac{\varepsilon^2}{\|\A\|^2},  \eta=(0.9^{j_D} )\varepsilon.
$
In Section~\ref{sec:small-noise}, $\delta$ is a deterministic bound on
the noise norm and $c_\eta$ is fixed independently of $\delta$.
For fixed $d$, the root-mean-square norm of the Gaussian noise is
$\varepsilon\sqrt d\asymp\varepsilon$. With $\A\ne0$ fixed and $j_D$
restricted to a bounded range, we recover the corresponding orders
$\sigma_D\asymp\varepsilon^2$ and $\eta\asymp\alpha_D\asymp\varepsilon$
as $\varepsilon\to0$,
where $\alpha_D=\sigma_D/\eta$ by \eqref{eq:alpha_eff}.
At each noise level, we select $j_M$ and $j_D$ separately using the
empirical residual criterion below.

For MYULA, the smoothing parameter and step size are given by
\begin{equation}\label{eq:num-MYULA-parameters}
 L_f=\frac{\|\A\|^2}{\sigma_M},\qquad
 \theta=\frac1{L_f},\qquad \gamma_M=\frac{\theta}{5}.
\end{equation}
Since $\alpha$ enters only the nonsmooth term in
\eqref{eq:num-MYULA-model}, both $\theta$ and $\gamma_M$ remain
fixed as $j_M$ varies \cite{DurmusMoulinesPereyra2022}. In particular,
$\gamma_M\leq 1/(L_f+\theta^{-1})$.

We compute the DULA step size for each pair $(\beta,j_D)$ using
\begin{equation}\label{eq:num-step-restrictions}
 L_D=\frac{\beta\|\A\|^2}{\sigma_D}+\eta^{-1},
 \qquad
 \gamma_D=\frac{1.8}{L_D+\eta^{-1}}.
\end{equation}
Here $L_D$ follows from \eqref{eq:L} with $c_0=1/(2\beta)$.
The choice of $\gamma_D$ satisfies the step size restriction
$\gamma_D\leq 2/(L_D+\eta^{-1})$ for the second-moment bounds in
Theorem~\ref{th:DULA_conv}.
For fixed $\beta$ and bounded $j_D$, $\gamma_D\asymp\varepsilon^2$,
although $\gamma_D$ may exceed $1/L_D$, the upper limit in
\eqref{eq:gamma_delta}.

We initialize DULA at $\lambda_0=0$ and MYULA at $X_0=0$.
For both penalties, $T(0)=0$. Let $B$ denote the burn-in length and $N$ the number of retained
samples for that run. We use the term conditional mean (CM)
for the mean under each model at the observed data $y^\delta$.
For DULA this is $\int_{\mathbb R^d}T(\lambda)\,\pi_d^{y^\delta}(d\lambda)$,
the mean of the induced primal distribution. For MYULA it is the mean
under the unsmoothed density $\rho_M$. We estimate these means by averaging
$x_k$ or $X_k$, respectively, over $k=B+1,\ldots,B+N$ as in
\eqref{eq:primal-sample-average}.

For a reconstruction $\widehat x$, we report the relative error and
peak signal-to-noise ratio (PSNR) defined by
\begin{equation}\label{eq:num-metrics}
 \mathrm{Err}=\frac{\|\widehat x-x^\dagger\|}{\|x^\dagger\|},
 \qquad \mathrm{MSE}=\frac1n\|\widehat x-x^\dagger\|^2,
 \qquad \mathrm{PSNR}=10\log_{10}\frac{I_{\max}^2}{\mathrm{MSE}}.
\end{equation}
We use $I_{\max}=1$ in both experiments.

\subsection{Seismic travel-time tomography}
\label{sec:seismic}

Seismic travel-time tomography is a geophysical imaging technique that reconstructs the spatial distribution of acoustic velocity (or its reciprocal, the slowness) from measured travel times of seismic waves. Under the ray approximation and assuming small velocity perturbations, the ray paths can be taken as straight lines, leading to a linear forward model
\[
\A x = b,
\]
where $x\in\mathbb{R}^n$ is the unknown slowness image, $b\in\mathbb{R}^d$ collects the observed travel-time data, and $\A\in\mathbb{R}^{d\times n}$ contains the lengths of ray segments within each pixel.

In the experiment, the forward operator \(\A\) is generated by \texttt{PRseismic} on a \(128\times128\) pixel grid \cite{GazzolaHansenNagy2019}.
Noisy data are generated by adding Gaussian white noise to the exact measurements:
\[
b_{\text{noisy}} = b_e + \varepsilon\,\xi,
\]
where $b_e=\A x^\dagger$,  $\varepsilon = \delta_{\text{rel}}\|b_e\|_{\infty}$,  and
$\xi\sim\mathcal N(0,I_d)$. Here $\delta_{\text{rel}}$ is the relative noise level, $\|\cdot\|_{\infty}$ denotes the maximum norm of vectors.
We take $\delta_{\rm rel}\in\{0.01,0.005,0.002\}$. %

\begin{figure}[htbp]
    \centering
    \setlength{\abovecaptionskip}{+0.1cm}
    \subfigure[]{\includegraphics[width=.46\linewidth]{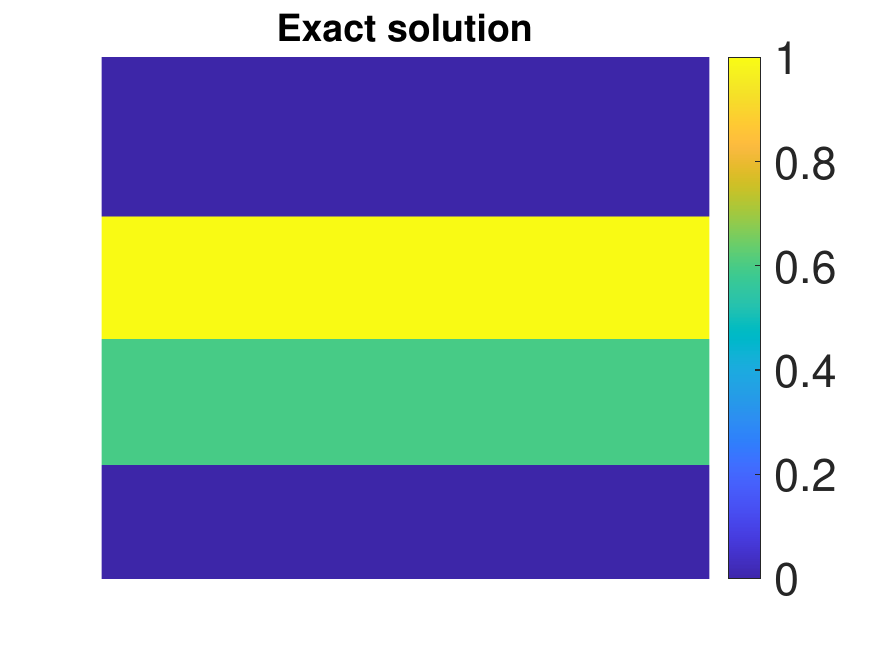}\label{fig:seismic_exact_solution}}
    \subfigure[]{\includegraphics[width=.46\linewidth]{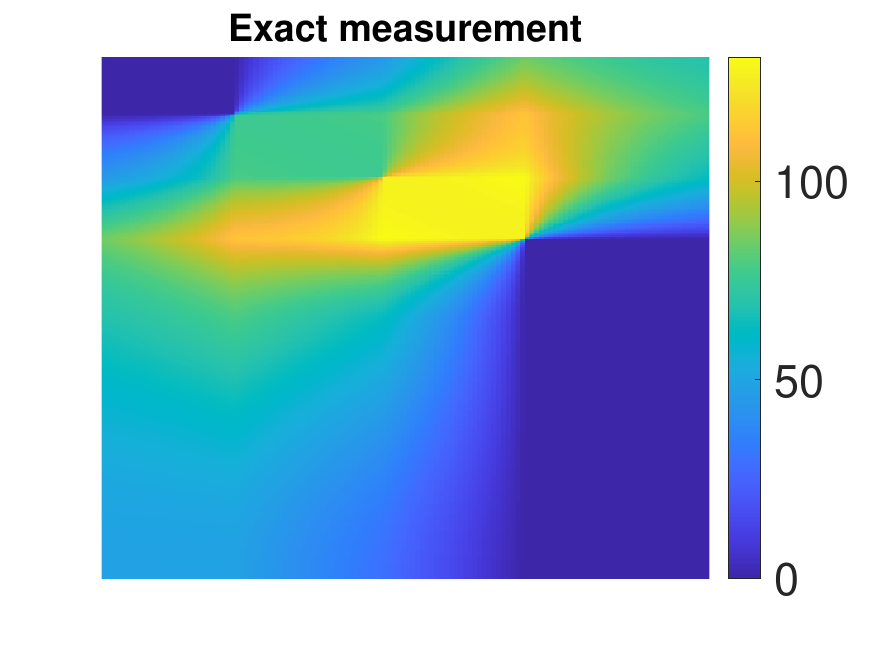}\label{fig:seismic_exact_data}}
    \caption{The exact solution to be recovered, and the corresponding measurement.}
    \label{fig:seismic_exact}
\end{figure}

We represent the image in an orthonormal wavelet basis to exploit
its sparsity in wavelet coordinates.
Let $\{\Phi_\ell\}_{\ell\in\mathcal I}$ denote the discrete
orthonormal basis associated with a five-level two-dimensional
Haar transform, including both approximation and detail components.
Then
\[
x=\sum_{\ell\in\mathcal I}
\langle x,\Phi_\ell\rangle\Phi_\ell.
\]
Writing $W$ for the corresponding orthogonal transform, the
wavelet coefficient vector and the inverse transform are
\begin{equation}\label{eq:seismic-wavelet-expansion}
z=Wx=(\langle x,\Phi_\ell\rangle)_{\ell\in\mathcal I},
\qquad
x=W^\top z=\sum_{\ell\in\mathcal I}z_\ell\Phi_\ell.
\end{equation}
The test image consists of two horizontal rectangular regions with
values $1$ and $0.6$ on a zero background. We construct the reference
image $x^\dagger$ by setting its Haar coefficients with magnitude
below $0.1$ to zero and applying the inverse transform  (Fig. \ref{fig:seismic_exact_solution}).

In DULA,  we use the wavelet version of the elastic-net regulariser in \eqref{eqn:R_L1},
\begin{equation}\label{eq:seismic-regulariser}
\mathcal R(x)=\frac{1}{2\beta}\|x\|^2+\|Wx\|_1, \qquad \beta=5.
\end{equation}
Since $W$ is orthogonal, the recovery map $T(\lambda)=\nabla\mathcal R^*(\A^*\lambda)$ is evaluated by applying the componentwise formula in \eqref{l2+l1} to $W\A^*\lambda$, including the factor $\beta$, and then taking the inverse wavelet transform.
For MYULA, we set $\Psi(x)=\|Wx\|_1$ in
\eqref{eq:num-MYULA-model}. Its proximal step applies soft thresholding
at level $\theta\alpha$ in the same Haar basis.

Let $\delta=\|b_{\mathrm{noisy}}-b_e\|$. Among the tested values of $j$,
we choose the one for which the mean residual norm
\[
 \frac{1}{N}\sum_{k=B+1}^{B+N}\|\A x_k-b_{\mathrm{noisy}}\|
\]
is closest to $\delta$. This gives $j_D=134$ at all three noise levels
and $j_M=34,40,49$ for $\delta_{\rm rel}=0.01,0.005,0.002$, respectively.

\begin{figure}[!htbp]
\centering
\includegraphics[width=0.98\textwidth]{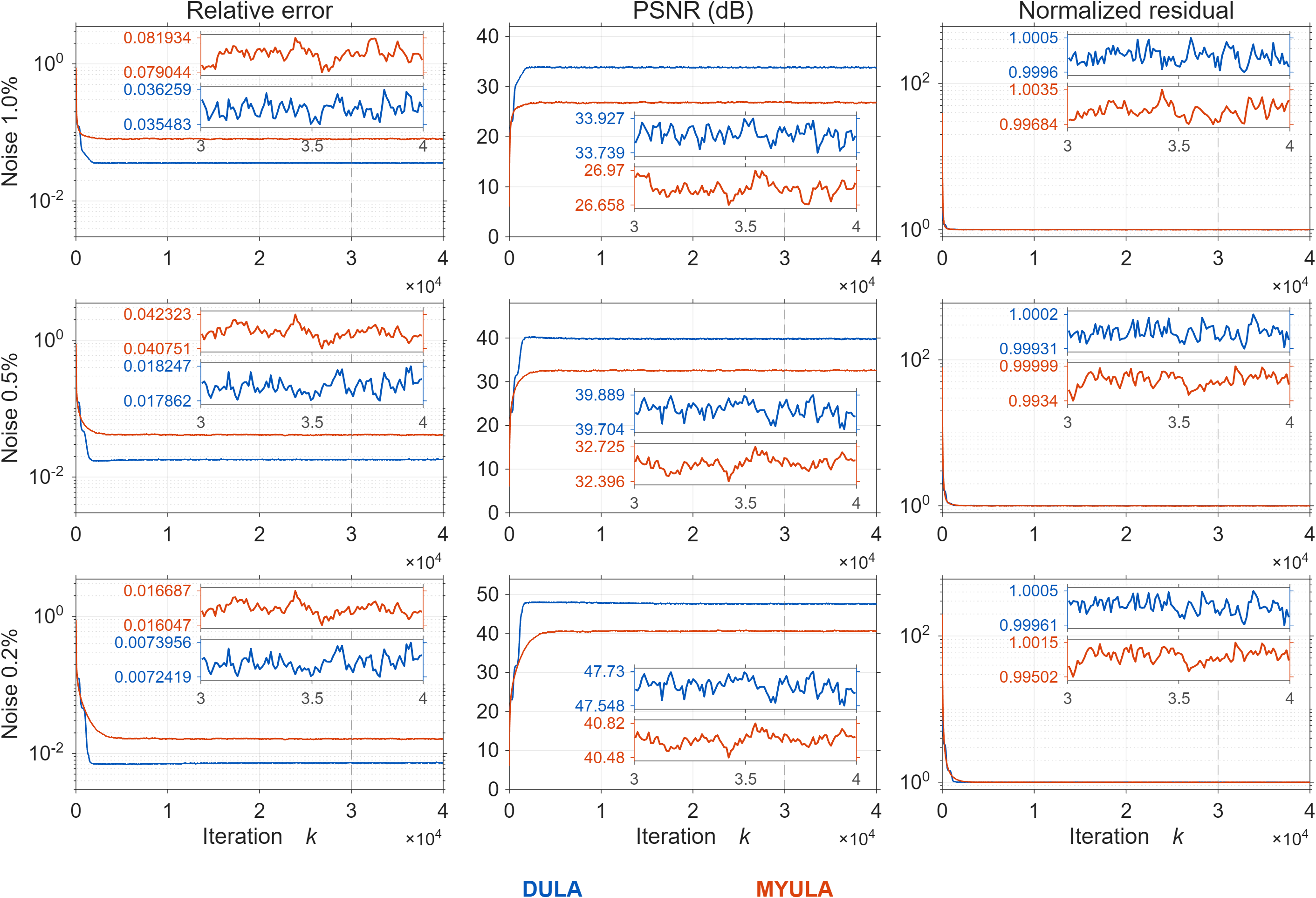}
\caption{Relative error, PSNR and residual ratio versus iteration for DULA (blue) and MYULA (orange).}
\label{fig:ex1_err}
\end{figure}

Figure~\ref{fig:ex1_err} shows one $40\,000$-step trajectory for each
method and noise level. We denote the relative error and residual ratio by
\[
 e_k=\frac{\|x_k-x^\dagger\|}{\|x^\dagger\|},
 \qquad r_k=\frac{\|\A x_k-b_{\mathrm{noisy}}\|}{\delta},
\]
respectively.
The horizontal axes give $k$ in units of $10^4$, and the vertical
axes for $e_k$ and $r_k$ are logarithmic. The dashed line marks
the end of burn-in ($B=30000$). The insets show averages over
successive blocks of $100$ retained samples ($N=10000$), with
a separate vertical scale for each method.

With the model parameters fixed, we compare the CM estimate with a
single iterate from the same trajectory, adapting the discrepancy
principle used in \cite{ZhangChen2024,WangXia2026}.

\begin{Rule}[Discrepancy principle for selecting a single iterate]\label{rule1}
For the reconstruction, select the first iterate $x_{k_*}$ generated during
sampling that satisfies
\[
 \|\A x_{k_*}-b_{\mathrm{noisy}}\|<\tau\delta,\qquad \tau=1.01.
\]
\end{Rule}

\begin{figure}[htbp]
\centering
\includegraphics[width=\linewidth]{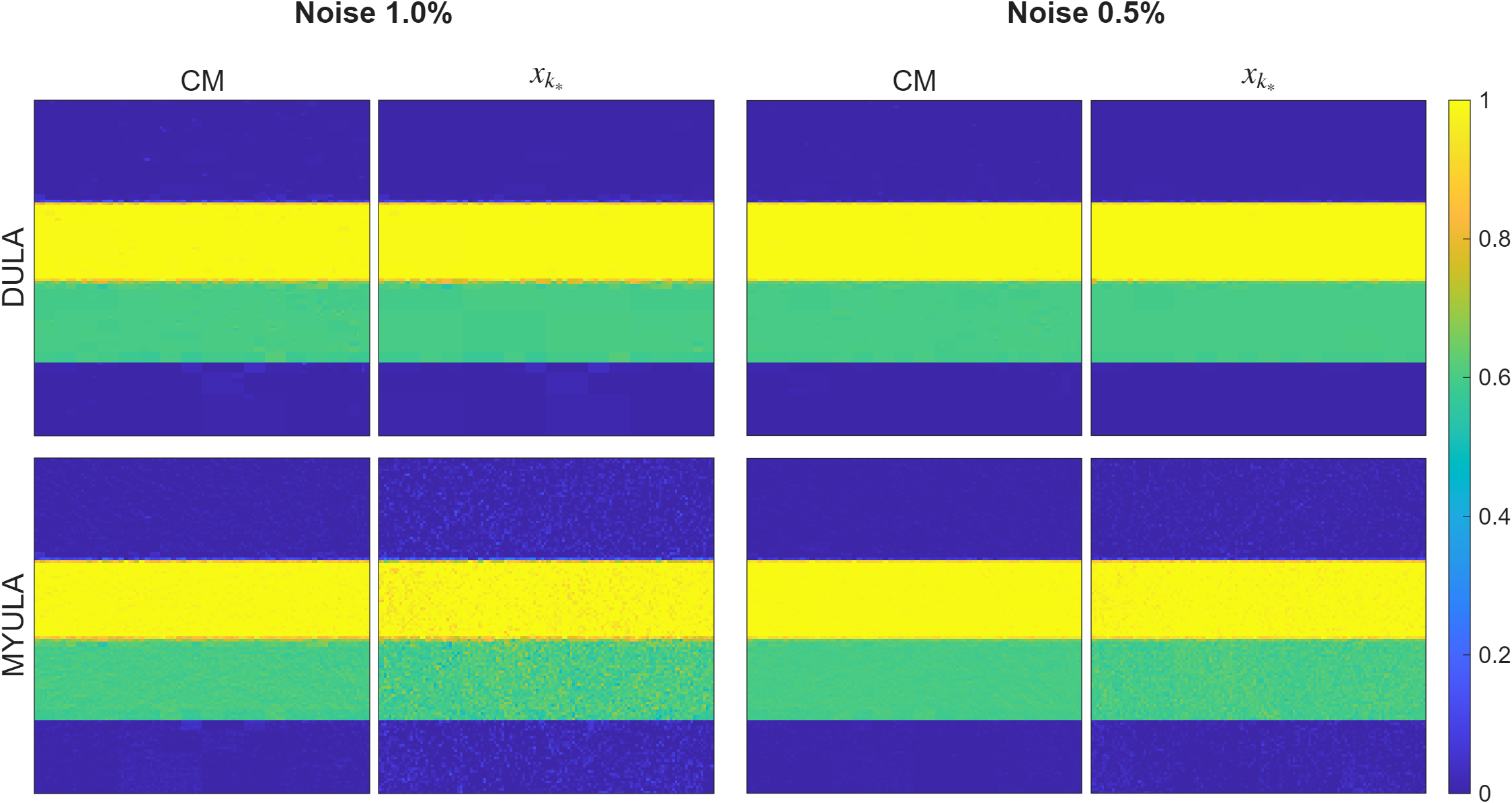}
\caption{Seismic reconstructions by the CM estimate and Rule~\ref{rule1} $(x_{k_*})$.}
\label{fig:ex1_recon}
\end{figure}

Both methods recover the two layers (Figure~\ref{fig:ex1_recon}).
At $\delta_{\rm rel}=0.01$, the DULA estimate shows less visible
pixel-to-pixel variation in the background and within the lower layer.
Across the three noise levels, the relative error of the DULA CM
estimate is lower than that of the MYULA CM estimate
(Table~\ref{tab:comparison}). For both methods, the CM estimate
also improves on the single iterate selected by Rule~\ref{rule1}.
All six selected iterates occur during burn-in, so this comparison
reflects both averaging and the additional iterations.

\begin{table}
    \centering
    \caption{Comparison of DULA and MYULA under different noise levels.}
\label{tab:comparison}
\setlength{\tabcolsep}{3pt}
\renewcommand{\arraystretch}{1.1}
\smallskip
\begin{tabular*}{\linewidth}{@{\extracolsep{\fill}}clrrrrr@{}}
\hline
 & & \multicolumn{2}{c}{CM} & \multicolumn{3}{c}{Rule~\ref{rule1}}\\
\cline{3-4}\cline{5-7}
$\delta_{\rm rel}$ & Method & Rel. error & PSNR (dB) & $k_*$ & Rel. error & PSNR (dB)\\
\hline
0.010 & DULA  & 0.03550 & 33.92 & 1524 & 0.03958 & 32.98\\
      & MYULA & 0.04782 & 31.34 & 1371 & 0.08680 & 26.16\\[2pt]
0.005 & DULA  & 0.01785 & 39.89 & 1524 & 0.01848 & 39.59\\
      & MYULA & 0.02378 & 37.40 & 1870 & 0.04650 & 31.58\\[2pt]
0.002 & DULA  & 0.00724 & 47.73 & 1537 & 0.00756 & 47.36\\
      & MYULA & 0.00956 & 45.32 & 3088 & 0.01875 & 39.47\\
\hline
\end{tabular*}
\end{table}

We complement the comparison of CM errors by examining the concentration
of the retained samples around the exact solution $x^\dagger$.
The empirical distribution of the $N$ retained images is
\[
 \widehat\mu_N=\frac{1}{N}\sum_{k=B+1}^{B+N}\mathfrak d_{x_k}.
\]
Its mean is the CM estimate $\widehat x_\delta$ in
\eqref{eq:primal-sample-average}, with $X_k$ in place of $x_k^\delta$
for MYULA.
The point-mass identity in the proof of
Theorem~\ref{thm:primal-consistency} and the variance decomposition give
\begin{align*}
 D_N^2
 :=\frac{\mathcal W_{2,X}^2(\widehat\mu_N,\mathfrak d_{x^\dagger})}
 {\|x^\dagger\|^2}
 =\frac{1}{N}\sum_{k=B+1}^{B+N} e_k^2
 =\underbrace{\frac{\|\widehat x_\delta-x^\dagger\|^2}{\|x^\dagger\|^2}}_{E_{\rm CM}^2}
 +\underbrace{\frac{\sum_{k=B+1}^{B+N}\|x_k-\widehat x_\delta\|^2}
 {N\|x^\dagger\|^2}}_{S_N^2}.
\end{align*}
This decomposition also holds for correlated samples.
At every noise level, DULA yields a smaller CM error and a smaller
empirical spread than MYULA (Tables~\ref{tab:comparison}
and~\ref{tab:seis-dist}). The central $95\%$ empirical interval for the relative errors $e_k$
is also narrower for DULA and lies entirely below the corresponding
interval for MYULA.
The difference in $S_N^2$ accounts for
approximately $80$--$82\%$ of the difference in $D_N^2$. As the noise level decreases, $S_N$ and $D_N$ decrease for both methods, indicating that the retained samples cluster more
tightly around the exact solution $x^\dagger$.
These observations concern the empirical
distribution of a single trajectory per setting. The bound
in \eqref{eq:primal-W2-rate} applies to the law of an individual
iterate under the small-noise assumptions.

\begin{figure}[htbp]
\centering
\includegraphics[width=.7\linewidth]{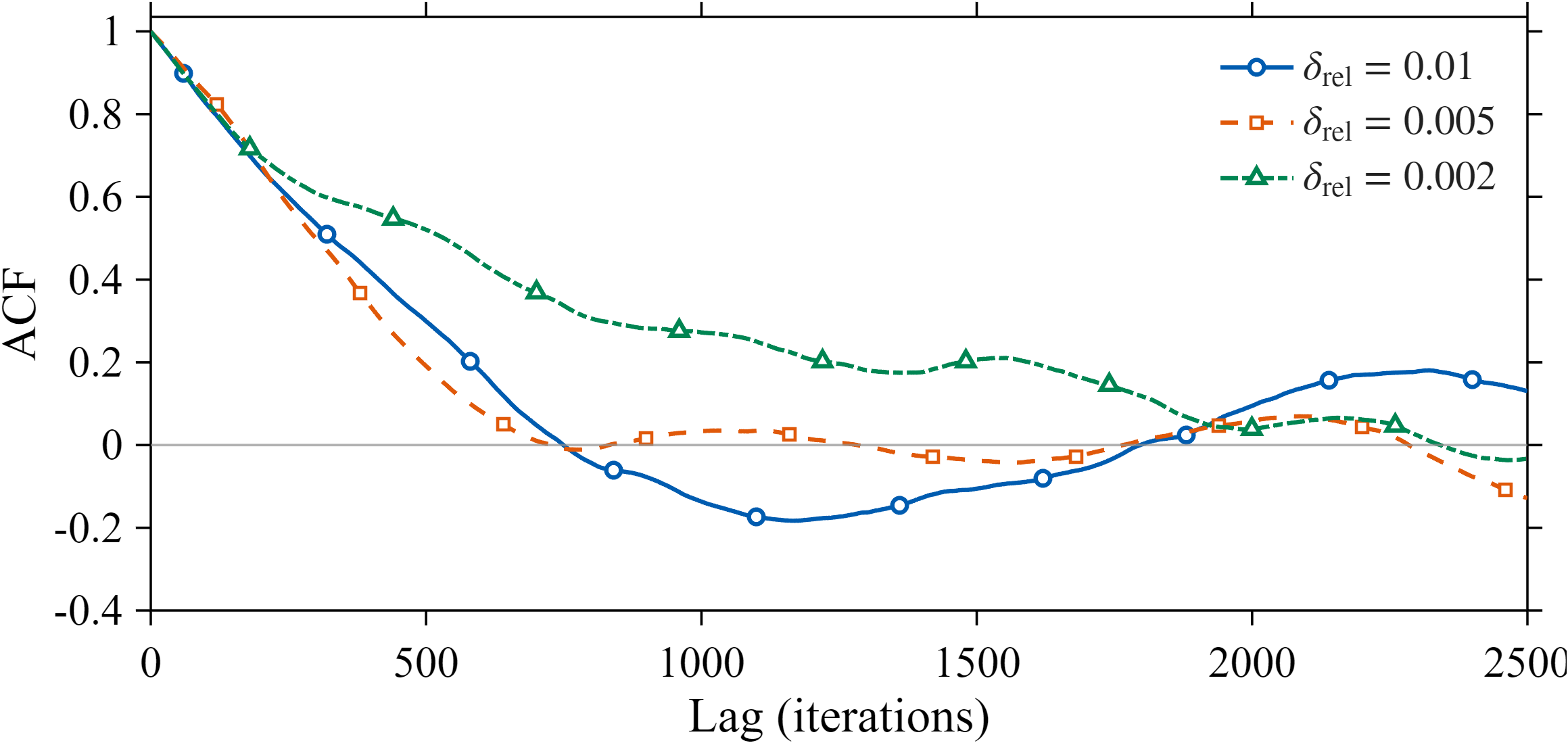}
\caption{ACF of the PC1 scores for the DULA samples at each noise level.}
\label{fig:seis-acf}
\end{figure}

To examine temporal dependence in the retained samples, we follow
\cite{DurmusMoulinesPereyra2022} and compute the autocorrelation
function (ACF) of the first principal component (PC1) scores.
For each chain, we project the centered samples onto the dominant
eigenvector of their empirical covariance matrix to obtain these scores.
Figure~\ref{fig:seis-acf} shows that the DULA ACFs initially decay
at similar rates across noise levels, with a slower subsequent decay
at the lowest noise level.

 \begin{table}[htbp]
\centering\small
\caption{Seismic error distributions and sampling diagnostics
for $10\,000$ retained images per run. }
\label{tab:seis-dist}
\setlength{\tabcolsep}{3pt}
\renewcommand{\arraystretch}{1.1}
\smallskip
\begin{tabular*}{.9\linewidth}{@{\extracolsep{\fill}}clcrr@{}}
\hline
$\delta_{\rm rel}$ & Method & Central 95\% of $e_k$ & $S_N$ & $D_N$\\
\hline
0.010 & DULA  & $[0.03545,0.03622]$ & 0.00488 & 0.03583\\
      & MYULA & $[0.07917,0.08190]$ & 0.06482 & 0.08055\\[2pt]
0.005 & DULA  & $[0.01784,0.01824]$ & 0.00248 & 0.01802\\
      & MYULA & $[0.04093,0.04209]$ & 0.03402 & 0.04151\\[2pt]
0.002 & DULA  & $[0.00723,0.00739]$ & 0.00098 & 0.00731\\
      & MYULA & $[0.01613,0.01658]$ & 0.01327 & 0.01635\\
\hline
\end{tabular*}
\end{table}

\subsection{CT image reconstruction}
In parallel-beam CT, we fix the observations and the TV
weight $\alpha_D$ and vary $\beta$ to study its effect on the DULA
reconstructions and sample spread.
 The reference image is the modified
Shepp--Logan phantom on a $256\times256$ grid.
We generate $\A$ with \texttt{paralleltomo} from AIR Tools II
\cite{HansenJorgensen2018}, using $367$ rays at each of the $45$ angles
$(1+4\ell)^\circ$, $\ell=0,\ldots,44$.
All runs use the same observations
\begin{equation*}
    b_{\mathrm{noisy}} = b_e + \varepsilon \, \xi, \quad
\xi\sim\mathcal N(0,I_d), \quad \varepsilon = 0.5.
\end{equation*}
The Shepp-Logan phantom is piecewise constant with sharp edges,  making TV regularization a natural choice.
We combine isotropic total variation (TV) with the intensity constraint
$C=[0,1]^n$, where $n=256^2$. With $\iota_C$ denoting the convex
indicator of $C$, we set
\begin{equation}\label{eqn:R_TVn}
 \Psi(x)=\operatorname{TV}(x)+\iota_C(x),\qquad
 \mathcal R(x)=\frac{1}{2\beta}\|x\|^2+\Psi(x),\qquad
 \beta\in\{0.1,1,10\}.
\end{equation}
DULA uses $\mathcal R$ and MYULA uses $g=\alpha\Psi$.
Both proximal subproblems are solved by a primal--dual method
\cite{ZC2008} with a relative primal--dual gap tolerance of $10^{-4}$
and a limit of $200$ inner iterations.

As in the seismic example, we set $\sigma_D$ and $\sigma_M$
and compute the step sizes according to Section~\ref{sec:num-protocol}.
The empirical residual criterion selects $j_D=96,108,111$ for
$\beta=0.1,1,10$, respectively, and $j_M=33$ for MYULA.

\begin{figure}[htbp]
\centering
\includegraphics[width=0.8\linewidth]{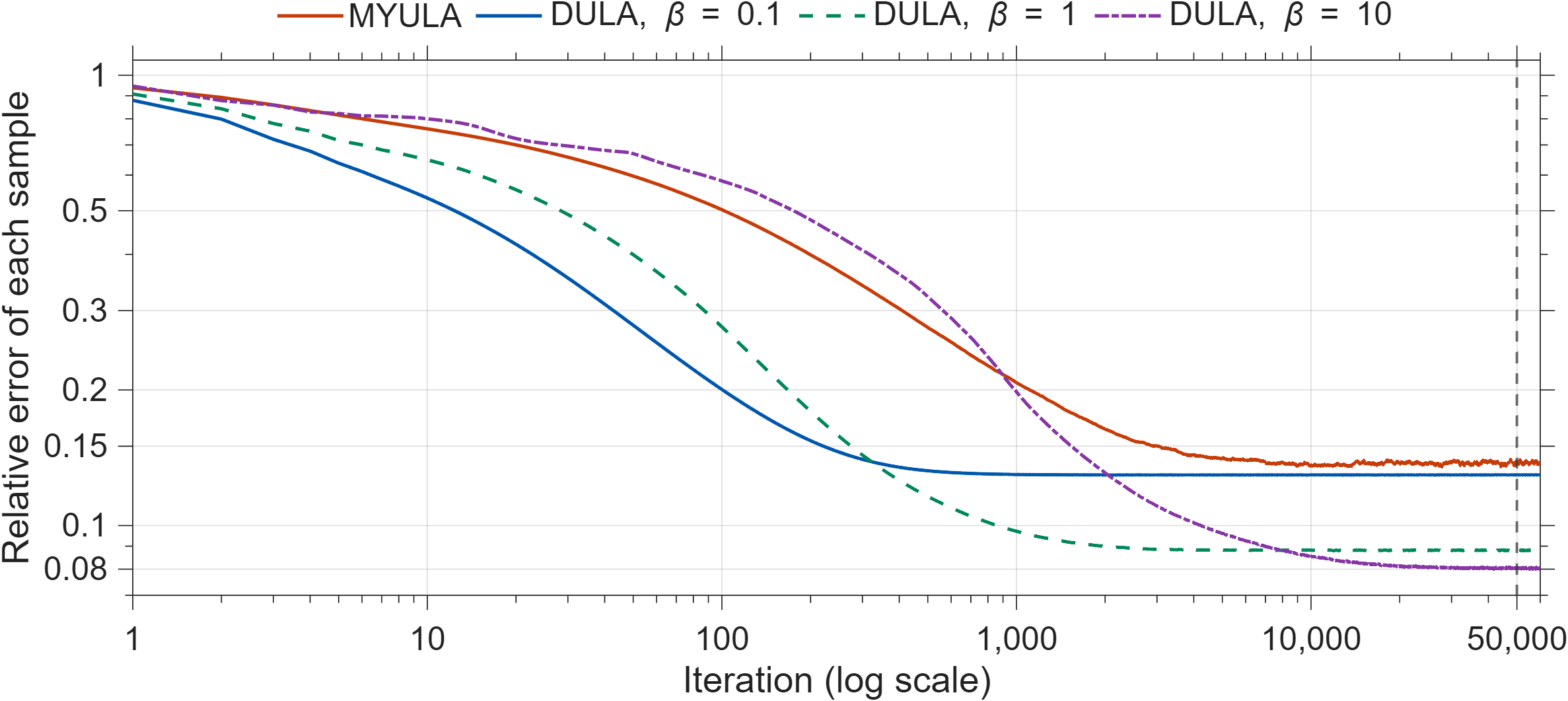}
\caption{{Relative error of individual samples in CT
reconstruction. Both axes are logarithmic. }}
\label{ex2:ct_err}
\end{figure}

After selecting the parameters, we start a fresh chain
for each configuration. We use $B=50\,000$ and $N=10\,000$ in both
the final parameter search and the reconstruction runs.
Figure~\ref{ex2:ct_err} shows the relative error $e_k$ of individual
samples over all $60\,000$ iterations of each reconstruction run.
The vertical dashed line
marks the end of burn-in at $k=50\,000$.
Among the DULA runs, the error initially falls fastest at
$\beta=0.1$ but levels off at the highest value. At $\beta=10$,
the error decreases more slowly at first and reaches the lowest
level by the end of burn-in.

\begin{figure}[htbp]
\centering
\includegraphics[width=\linewidth]{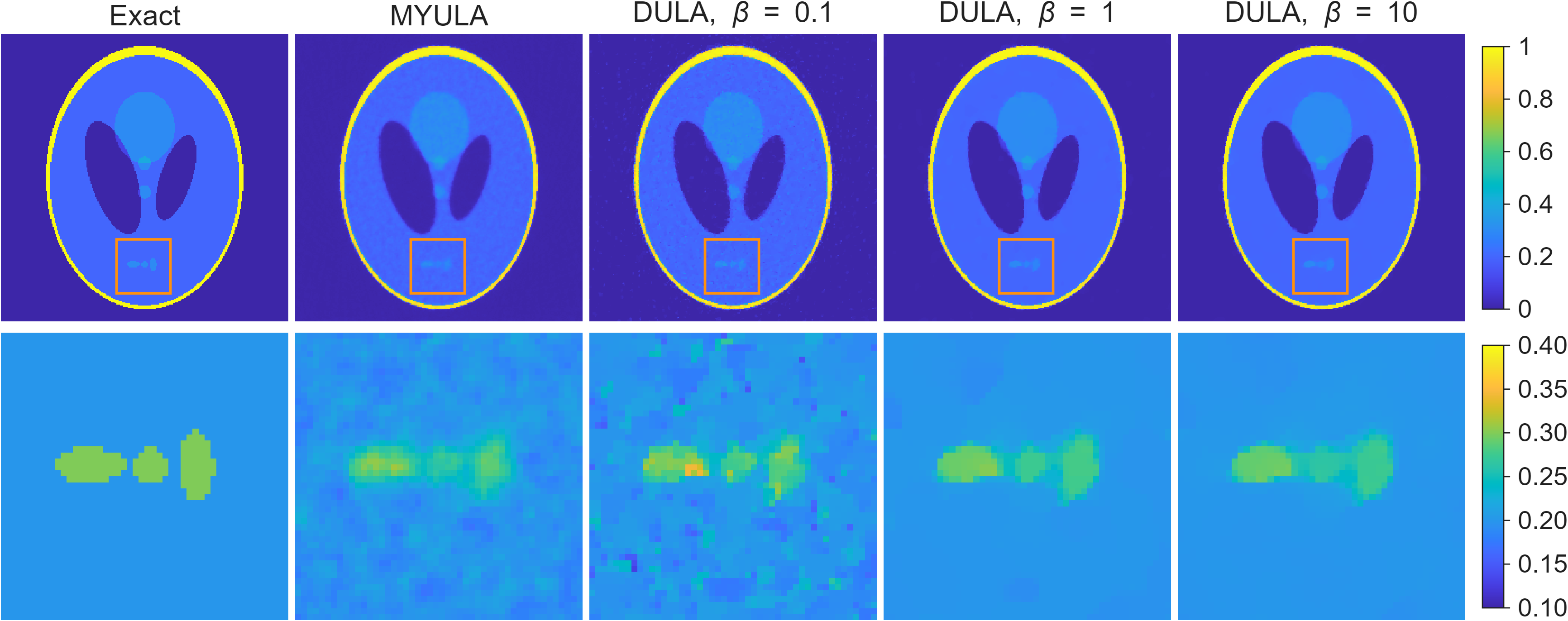}
\caption{CT reference image and CM reconstructions
(top). The bottom row enlarges the marked
$48\times48$ regions.}
\label{ex2:ct_recon}
\end{figure}

Figure~\ref{ex2:ct_recon} shows the CM estimates obtained
by averaging the last $10000$ samples of each chain. In the enlarged
region, the background around the three small inclusions is smoother
for DULA at $\beta=1$ and $10$ than for either DULA at $\beta=0.1$
or MYULA.
Table~\ref{tab:ct_comparison} summarizes the reconstruction
errors and sample spread for the four runs. The mean residual ratios
over the retained samples are $0.982$, $1.010$ and $1.007$ for DULA
at $\beta=0.1,1,10$, respectively, and $1.349$ for MYULA.
Across the three DULA runs, $E_{\rm CM}$ decreases as
$\beta$ increases, while $S_N$ increases. At $\beta=1$ and $10$,
DULA yields lower CM errors than MYULA. At $\beta=0.1$, DULA has a
smaller $D_N$ but a larger $E_{\rm CM}$ than MYULA. By the decomposition
$D_N^2=E_{\rm CM}^2+S_N^2$ in Section~\ref{sec:seismic}, the larger
spread for MYULA accounts for the greater reduction in squared
relative error upon averaging.

\begin{table}[htbp]
\centering\small
\renewcommand{\arraystretch}{1.1}
\caption{CT reconstruction errors and sample spread
for the last $10\,000$ samples of each chain.}
\label{tab:ct_comparison}
\smallskip
\begin{tabular*}{0.85\linewidth}{@{\extracolsep{\fill}}lcrrr@{}}
\hline
Method & $\beta$ & $E_{\rm CM}$ & $S_N$ & $D_N$\\
\hline
MYULA & --  & 0.11723 & 0.07264 & 0.13791\\
DULA  & 0.1 & 0.12949 & 0.00137 & 0.12950\\
DULA  & 1   & 0.08808 & 0.00196 & 0.08810\\
DULA  & 10  & 0.08030 & 0.00342 & 0.08038\\
\hline
\end{tabular*}
\end{table}

\begin{remark}[Dependence of the DULA step size on $\beta$]\label{rem:ct-beta-step}
{With $\eta$ chosen separately for each $\beta$,
\eqref{eq:num-step-restrictions} gives
$
 \gamma_D(\beta)=\frac{1.8}{\beta\|\A\|^2/\sigma_D+2/\eta(\beta)}.
$
For $\beta=0.1,1,10$, the first term in the denominator dominates,
and the step sizes are approximately $3.55\times10^{-8}$,
$3.55\times10^{-9}$ and $3.56\times10^{-10}$, respectively.
The slower initial decrease in error at larger $\beta$ in
Figure~\ref{ex2:ct_err} is consistent with these smaller steps.
The dual target also changes with $\beta$ and $\eta$, so the
trajectories do not isolate the effect of the step size.}
\end{remark}

\section{Conclusion}
We constructed a dual probability model for linear inverse problems with
strongly convex, possibly nonsmooth regularizers. The dual posterior and
its induced primal distribution are Hellinger stable. For finite data,
DULA samples in the data space and maps the resulting samples to the
primal space. We established non-asymptotic Wasserstein error bounds
and, under a source condition and suitable parameter choices,
small-noise convergence rates. Seismic and CT experiments illustrate
the recovery of sparse and piecewise constant structures.

These results motivate further work on computational efficiency and
practical parameter selection. The small-noise analysis gives a sufficient
burn-in length $k_\delta$ of order $\delta^{-1}\log(1/\delta)$, while the
experiments use a fixed burn-in length. Preconditioned or accelerated
Langevin schemes could reduce the required burn-in and computational
cost, and their convergence properties deserve further investigation.
The theoretical parameter choices are a priori, whereas the experiments
use an empirical discrepancy-based criterion. Developing and analyzing
a posteriori and heuristic parameter choice rules would strengthen
the connection between the theory and practical implementation,
including settings with an unknown noise level.

\clearpage
\section*{Disclosure on AI Use}
The authors developed the proposed method and its underlying theory. OpenAI's ChatGPT and Codex were used to assist with
English language editing and polishing, literature searches,
checking the authors' proofs. The authors assume responsibility for all content.

\end{document}